\documentclass[11pt]{amsart}

\usepackage[letterpaper,margin=1.1in]{geometry}
\usepackage[T1]{fontenc}
\usepackage{lmodern}
\usepackage{amsmath,amssymb,amsthm,mathtools}
\usepackage[shortlabels]{enumitem}
\usepackage[colorlinks=true,linkcolor=blue,citecolor=blue,urlcolor=blue]{hyperref}

\numberwithin{equation}{section}

\theoremstyle{plain}
\newtheorem{theorem}{Theorem}[section]
\newtheorem{proposition}[theorem]{Proposition}
\newtheorem{lemma}[theorem]{Lemma}
\newtheorem{corollary}[theorem]{Corollary}
\theoremstyle{definition}
\newtheorem{definition}[theorem]{Definition}
\newtheorem{example}[theorem]{Example}
\newtheorem{problem}{Problem}
\theoremstyle{remark}
\newtheorem{remark}[theorem]{Remark}

\newcommand{\R}{\mathbb{R}}
\newcommand{\N}{\mathbb{N}}
\newcommand{\norm}[1]{\lVert #1\rVert}
\newcommand{\abs}[1]{\lvert #1\rvert}
\newcommand{\dual}[2]{\langle #1,#2\rangle}
\newcommand{\weak}{\rightharpoonup}
\newcommand{\wstar}{\overset{*}{\rightharpoonup}}
\newcommand{\sn}{\mathsf{p}}          
\newcommand{\sq}{\mathsf{q}}          
\newcommand{\CM}{\mathrm{CM}}         
\newcommand{\cK}{\mathcal{K}}
\newcommand{\cN}{\mathcal{N}}         
\newcommand{\cA}{\mathcal{A}}
\newcommand{\cB}{\mathcal{B}}
\newcommand{\eps}{\varepsilon}
\newcommand{\sgn}{\operatorname{sgn}}
\newcommand{\dv}{\operatorname{div}}
\newcommand{\cl}{\operatorname{cl}}
\newcommand{\spn}{\operatorname{span}}

\hypersetup{
    unicode=true,
    pdftitle={Compact moduli of continuity and semibounded variation of nonlinear operators},
    pdfauthor={Pavlo O. Kasyanov}
}

\begin{document}

\title[Compact moduli of continuity and semibounded variation]{Compact moduli of continuity and semibounded variation\\
of nonlinear operators}

\author{Pavlo O. Kasyanov}
\address{Institute for Applied System Analysis, 37 Beresteiskyi Avenue, Building 35, Kyiv 03056, Ukraine}
\address{Kyiv School of Economics, 3 Mykoly Shpaka Street, Kyiv 03113, Ukraine}
\address{Stony Brook University, 100 Nicolls Road, Stony Brook, NY 11794, USA}
\email{p.o.kasyanov@gmail.com}
\urladdr{\href{https://orcid.org/0000-0002-6662-0160}{ORCID: 0000-0002-6662-0160}}

\thanks{This work was supported by the U.S. Office of Naval Research under Grant No.~N00014-24-1-2646.}

\begin{abstract}
We prove that an operator $A\colon X\to X^*$ on a reflexive Banach space is weak-to-strong continuous
if and only if it has a compact modulus of continuity, that is,
$\sn^*(Au-Av)\le\omega_R(\sn(u-v))$ on every ball, where $\sn$ is a single seminorm that is compact
relative to the norm and $\sn^*$ is its dual seminorm; equivalently, $A=i^*Bi$, where $i$ is a compact
linear operator and $B$ is uniformly continuous on the images of balls. Consequently, the sum of an operator with semibounded variation in the sense of
Dubinskii and a weak-to-strong continuous operator has semibounded variation. This removes a
structural hypothesis from an earlier theorem of the author and yields its intrinsic form
$A_0+i^*Bi$ without reflexivity or density assumptions. Examples show that reflexivity, the
compactness of $i$ and the continuity of $B$ cannot be dropped. We derive a nonlinear inequality of
Peetre--Tartar type and show that a nonlocal diffusion operator has semibounded variation if and only if the modulus of
continuity of its coefficient is $o(t^{1/2})$. In Bochner spaces, Nemytskii operators of natural
growth have semibounded variation on the space of functions with a time derivative, but in general
not on $L_p(0,T;V)$. Applications include nonlocal quasilinear variational inequalities with
non-Lipschitz lower-order terms and a nonlocal parabolic equation without uniqueness.
\end{abstract}

\maketitle

\section{Introduction}\label{sec:intro}

In this paper we consider operators $A\colon X\to X^*$ on a Banach space $X$ that are continuous from
the weak topology of $X$ to the norm topology of $X^*$, and their place in Dubinskii's theory of
operators with semibounded variation. We establish that on a reflexive space these are exactly the
operators that satisfy a two-sided estimate with respect to a single compact seminorm, measured in
the dual seminorm.

\subsection{A motivating problem}\label{ss:motivation}
The following problem shows which information pseudomonotonicity does not provide. Let
$\Omega\subset\R^N$ be a bounded open set, $p\in(1,+\infty)$, $p>2N/(N+2)$, and consider the nonlocal
quasilinear Dirichlet problem
\begin{equation}\label{eq:mp}
 -\Delta_p u+m\Bigl(\int_\Omega\kappa\,u\,dx\Bigr)\,g(x,u)=f\quad\text{in }\Omega,\qquad u=0\quad\text{on }\partial\Omega ,
\end{equation}
where $\Delta_pu=\dv(\abs{\nabla u}^{p-2}\nabla u)$, $\kappa\in L_2(\Omega)$,
$f\in W^{-1,p'}(\Omega)$, and the functions $m\colon\R\to\R$, $g\colon\Omega\times\R\to\R$ are
continuous in the scalar variables and have at most linear growth. No monotonicity, sign, Lipschitz
or H\"older condition is imposed; a typical example is
\begin{equation}\label{eq:wild}
 g(x,s)=\frac{\cos s\;\sgn s}{\log\bigl(e+1/\abs{s}\bigr)},\qquad m(r)=\min\{\abs{r}^{1/2},1\}.
\end{equation}
For $X=W_0^{1,p}(\Omega)$ problem \eqref{eq:mp} is the equation $Au=f$ in $X^*$ with $A=A_0+A_1$,
where $A_0=-\Delta_p$ is monotone and the lower-order term $A_1$ maps weakly convergent sequences to
norm convergent ones, because $X$ is compactly embedded in $L_2(\Omega)$. Hence $A$ is pseudomonotone
in the sense of Brezis \cite{Brezis1968}, and the equation is solvable if $A$ is coercive
\cite{Browder1963}. However, pseudomonotonicity is formulated along weakly convergent sequences and
provides no inequality between two given points of $X$. The following questions arise.
\begin{enumerate}[label=\textup{(Q\arabic*)},leftmargin=*]
\item Dubinskii's solvability theory \cite{Dubinskii1968,Dubinskii1979} and its extensions to
variational inequalities and inclusions
\cite{IvanenkoMelnik1988,ZgurovskyMelnik2004,KasyanovMelnik2008,ZgurovskyMelnikKasyanov2011b} are
based on the inequality
\begin{equation}\label{eq:sbv-intro}
 \dual{Au-Av}{u-v}\ \ge\ -C\bigl(R;\norm{u-v}'\bigr)\qquad\text{for all }u,v\in X\text{ such that }\norm{u},\norm{v}\le R,
\end{equation}
where $\norm{\cdot}'$ is a (semi)norm compact relative to $\norm{\cdot}$ and $C(R;t)=o(t)$ as
$t\to0+$. Does $A$ satisfy \eqref{eq:sbv-intro}? The known criteria require Lipschitz or locally
polynomial bounds for the lower-order term.
\item If $p\le2$ and $g$ has linear growth, then $A$ need not be coercive, and solutions are in
general not unique. How far apart can two solutions with close data be? Is the solution set norm
compact? How many functionals determine a solution?
\item For the parabolic counterpart of \eqref{eq:mp} the space $L_p(0,T;W_0^{1,p}(\Omega))$ is not
compactly embedded in $L_p(0,T;L_2(\Omega))$; compactness holds only on the space $W$ of functions
with a time derivative. In which sense does the lower-order term have semibounded variation?
\end{enumerate}

\subsection{Background and the result to be extended}\label{ss:background}
We recall the two classes of operators involved, the theorem relating them, and known results on
weak-to-strong continuous maps.

Browder \cite{Browder1963} proved that a demicontinuous coercive operator $G$ on a separable reflexive
space is surjective if $G+C$ is monotone for some weak-to-strong continuous operator $C$.
Independently, Dubinskii introduced condition \eqref{eq:sbv-intro}, called it \emph{semibounded
variation}, and proved the surjectivity of coercive demicontinuous operators with this property
\cite{Dubinskii1968}; see also \cite{Dubinskii1965,DubinskiiPokhozhaev1967}. Radially continuous
operators with semibounded variation are locally bounded and pseudomonotone \cite{Solonukha1997}. The
class was developed for multivalued maps, $w_{\lambda_0}$-pseudomonotone maps and noncoercive
evolution inclusions in
\cite{IvanenkoMelnik1988,ZgurovskyMelnik2004,Solonukha1997,KasyanovMelnikToscano2007,KasyanovMelnik2008,KasyanovMelnikToscano2010,ZgurovskyMelnikKasyanov2011a,ZgurovskyMelnikKasyanov2011b},
and it remains in use; see, e.g., \cite{Solonukha2023}. For pseudomonotone operators
\cite{Brezis1968}, operators of the calculus of variations \cite{LerayLions1965,Lions1969},
generalized pseudomonotone operators \cite{BrowderHess1972} and operators of class $(S)_+$
\cite{Browder1970,Skrypnik1994} we refer to
\cite{Zeidler1990,Showalter1997,Roubicek2013,PapageorgiouRadulescuRepovs2019}. The relation between
Browder's class and Dubinskii's class was established in the author's dissertation
\cite{Kasyanov2010thesis} (see also \cite{Kasyanov2010}).

\begin{theorem}[{\cite[Theorem~2.1.2 and Corollary~2.1.2]{Kasyanov2010thesis}}]\label{thm:old}
Let $X$ be a reflexive Banach space, and let $A\colon X\to X^*$ be a weak-to-strong continuous
operator that satisfies the following condition:
\begin{enumerate}[label=\textup{(H3)},leftmargin=*]
\item there exists a compact seminorm $\mu$ on $X$ such that $\mu(u-v)=0$ implies $Au=Av$.
\end{enumerate}
Then $A$ has semibounded variation. In particular, if $X$ is compactly and densely embedded in a
reflexive Banach space $Z$, $A_0\colon X\to2^{X^*}$ is monotone and $A_1\colon Z\to Z^*$ is
demicontinuous, then $A_0+A_1$ has semibounded variation.
\end{theorem}

Several related conditions are particular cases or relatives of \eqref{eq:sbv-intro}. The local
monotonicity condition of Liu and R\"ockner \cite{LiuRockner2010,Liu2011,LiuRockner2013} for an
evolution triple $(V;H;V^*)$ is, for coefficients bounded on bounded sets, an inequality of the form
\eqref{eq:sbv-intro} with a quadratic function $C$ and the norm of $H$; it was generalized to fully
local monotonicity in \cite{RocknerShangZhang2024}. The strictly submonotone maps of Spingarn
\cite{Spingarn1981} (see also \cite{Georgiev1997,DaniilidisGeorgiev2004}) satisfy a local version of
\eqref{eq:sbv-intro} with the norm itself instead of a compact seminorm, and the relaxed monotonicity
conditions of the theory of hemivariational inequalities \cite{MigorskiOchalSofonea2013} have the
same form with $C(t)=ct^2$.

By a classical result of Vainberg, a weak-to-strong continuous operator on a ball of a reflexive
space is compact and uniformly continuous in the norm \cite{Vainberg1964}; cf.\ \cite{Kolomy1967}.
Maps that are weakly uniformly continuous on bounded sets were studied in infinite-dimensional
holomorphy and approximation theory \cite{AronProlla1980,AronHervesValdivia1983}, where
factorizations $f=g\circ S$ through a compact operator $S$ were obtained for holomorphic and
differentiable maps \cite{GonzalezGutierrez1996,CiliaGutierrez2009,CiliaGutierrezSaluzzo2009}. These
results concern uniform continuity in the norm of the target space, whereas
\eqref{eq:sbv-intro} requires an estimate in the duality between $X$ and $X^*$ with respect to a
single compact seminorm. To the best of our knowledge, such an estimate was available only under
additional hypotheses, as in Theorem~\ref{thm:old}.

\subsection{Main results and organization of the paper}\label{ss:results}
The central result is the compact modulus theorem (Theorems~\ref{thm:main} and \ref{thm:reflexive});
the others follow from it, show its sharpness, or apply it.

For a seminorm $\sn$ on $X$ let $\sn^*(f)=\sup\{\dual fw:\sn(w)\le1\}$, $f\in X^*$, be the dual
seminorm, and let $B_R$ be the closed ball of radius $R$ in $X$. We prove that an operator
$A\colon X\to X^*$ on a reflexive Banach space is weak-to-strong continuous if and only if there
exist a compact seminorm $\sn$ on $X$ and moduli $\omega_R$ such that
\begin{equation}\label{eq:CM-intro}
 \sn^*(Au-Av)\le\omega_R\bigl(\sn(u-v)\bigr)\qquad\text{for all }u,v\in B_R,\ R>0,
\end{equation}
and if and only if $A=i^*Bi$, where $i\colon X\to Z$ is a compact linear operator and $B$ is uniformly
continuous on the closures of the sets $i(B_R)$; the last two properties are equivalent in an
arbitrary Banach space. Property \eqref{eq:CM-intro}, which we call a \emph{compact modulus of
continuity}, implies $\abs{\dual{Au-Av}{w}}\le\omega_R(\sn(u-v))\,\sn(w)$ for all $w\in X$, that is, a
two-sided version of \eqref{eq:sbv-intro} with one seminorm for all radii. In particular, hypothesis
\textup{(H3)} of Theorem~\ref{thm:old} is superfluous (Corollary~\ref{cor:H3}), and its second
statement holds for arbitrary Banach spaces $X$, $Z$ and a compact linear operator $i\colon X\to Z$,
without reflexivity, density or injectivity (Corollary~\ref{cor:intrinsic}). The proof has two
ingredients: a countable determination lemma (Lemma~\ref{lem:countable}), which replaces
\textup{(H3)} in nonseparable spaces, and the gauge $f\mapsto\norm f^{-\gamma}f$, $\gamma\in(0,1)$,
which converts an estimate in the norm of $X^*$ into an estimate in the dual seminorm; for
$\gamma=\frac12$ this device was used in \cite{Kasyanov2010thesis}.

The paper is organized as follows. Section~\ref{sec:prelim} contains preliminaries, and
Section~\ref{sec:main} the main theorem. Section~\ref{sec:structure} is devoted to the admissible
exponents $\gamma$, a nonlinear inequality of Peetre--Tartar type \cite{Peetre1961,Tartar2007}, and
the linear and quadratic cases. In Section~\ref{sec:examples} we show that the hypotheses cannot be
dropped and that the nonlocal diffusion operator of Chipot and Lovat
\cite{ChipotLovat1997,ChipotLovat1999} separates semimonotone operators, operators with semibounded
variation and pseudomonotone operators. Section~\ref{sec:bochner} deals with Nemytskii operators in
Bochner spaces, and Section~\ref{sec:applications} with applications, including the answers to
\textup{(Q1)}--\textup{(Q3)}. Section~\ref{sec:open} lists open problems.

\section{Preliminaries}\label{sec:prelim}

We collect the properties of compact seminorms and of their dual seminorms on which the main theorem
rests. Then we recall the classes of operators under consideration.

\subsection{Moduli and compact seminorms}\label{ss:seminorms}
Compactness enters the results below through seminorms that are compact relative to the norm.

All Banach spaces are real. For a Banach space $X$ we denote by $\norm{\cdot}$ its norm, by $X^*$ its
dual space, by $\dual fu$ the pairing of $f\in X^*$ and $u\in X$, and by $B_R$ the closed ball of
radius $R$ centered at the origin. The symbols $\to$, $\weak$ and $\wstar$ stand for strong, weak and
weak$^*$ convergence; continuity with respect to a weak or weak$^*$ topology is always understood
\emph{sequentially}. Operators need not be linear. For the standard facts of functional analysis we
refer to \cite{Brezis2011}.

A \emph{modulus} is a nondecreasing function $\omega\colon[0,+\infty)\to[0,+\infty)$ such that
$\omega(0)=0=\lim_{t\to0+}\omega(t)$. By $\cN$ we denote the set of continuous functions
$C\colon[0,+\infty)\to[0,+\infty)$ such that $C(t)/t\to0$ as $t\to0+$.

\begin{lemma}\label{lem:moduli}
The following statements hold.
\begin{enumerate}[label=\textup{(\alph*)}]
\item If $\omega$ is a modulus, then $\tilde\omega(t)=\int_1^2\omega(ts)\,ds$ is a continuous modulus
and $\omega(t)\le\tilde\omega(t)\le\omega(2t)$; in particular, $t\mapsto t\,\tilde\omega(t)$ belongs to
$\cN$.
\item If $C\in\cN$, then $\bar C(t)=\max_{0\le s\le t}C(s)$ is nondecreasing, $\bar C\ge C$ and
$\bar C\in\cN$.
\item Let $g\colon[0,+\infty)\to[0,+\infty)$ be nondecreasing, $g(0)=0=\lim_{t\to0+}g(t)$ and
$g(t)\le M(1+t)$ for some $M\ge0$. Then the least concave majorant $\hat g$ of $g$ is continuous,
nondecreasing, concave, $\hat g(0)=0$ and $\hat g(t)\le M(1+t)$; if $g\le M$, then $\hat g\le M$.
\end{enumerate}
\end{lemma}

\begin{proof}
Statements (a) and (b) are obvious. (c) If $g\le\delta$ on $[0,t_0]$, then the affine function
$\delta+M(1+t_0)t/t_0$ majorizes $g$; thus $\hat g(t)\to0=\hat g(0)$ as $t\to0+$. The remaining
properties hold, because $M(1+t)$ and $M$ are concave, and a finite concave function on $[0,+\infty)$
that is bounded from below is nondecreasing and continuous on $(0,+\infty)$.
\end{proof}

\begin{definition}\label{def:compact-seminorm}
A seminorm $\sn$ on a Banach space $X$ is \emph{compact} if it is continuous, i.e.\
$\sn\le c\norm{\cdot}$ for some $c\ge0$, and every bounded sequence in $X$ has a subsequence that is
a Cauchy sequence with respect to $\sn$.
\end{definition}

This is the notion of a (semi)norm ``compact relative to $\norm{\cdot}$'' from
\cite{Dubinskii1968,Kasyanov2010thesis}. The following characterizations are standard.

\begin{lemma}\label{lem:compact-seminorm}
For a seminorm $\sn$ on a Banach space $X$ the following statements are equivalent:
\begin{enumerate}[label=\textup{(\alph*)}]
\item $\sn$ is compact;
\item $\sn(u)=\norm{Tu}_Z$ for a Banach space $Z$ and a compact linear operator $T\colon X\to Z$;
\item $\sn(u)=\sup_{f\in K}\abs{\dual fu}$ for a norm compact set $K\subset X^*$.
\end{enumerate}
Each of them implies
\begin{enumerate}[label=\textup{(\alph*)},resume]
\item if $u_n\weak u$ in $X$, then $\sn(u_n-u)\to0$;
\end{enumerate}
if $X$ is reflexive, then \textup{(d)} is equivalent to \textup{(a)--(c)}.
\end{lemma}

\begin{proof}
(a)$\Rightarrow$(b): let $Z$ be the completion of $X/\{\sn=0\}$ with respect to the norm induced by
$\sn$, and let $T$ be the quotient map. (b)$\Rightarrow$(c): the set $K=T^*(B_{Z^*})$ is weak$^*$
compact and, by Schauder's theorem, relatively norm compact. (c)$\Rightarrow$(a) follows from the
Arzel\`a--Ascoli theorem applied to the functions $f\mapsto\dual f{u_n}$ on $K$, and
(b)$\Rightarrow$(d) is a property of compact operators. (d)$\Rightarrow$(a) for reflexive $X$: if
$\sn(u_n)\ge n^2$ for some $u_n\in B_1$, then $u_n/n\to0$ and $\sn(u_n/n)\ge n$, which contradicts
(d); thus $\sn$ is continuous, and bounded sequences have weakly convergent subsequences.
\end{proof}

A set $K$ as in (c) is called a \emph{generating set} of $\sn$, and we write $\sn=\sn_K$. The
\emph{dual seminorm} of a seminorm $\sn$ on $X$ is the extended norm
\[
 \sn^*(f)=\sup\{\dual fw:\ w\in X,\ \sn(w)\le1\}\in[0,+\infty],\qquad f\in X^*.
\]

\begin{lemma}\label{lem:dualsn}
Let $\sn$, $\sq$ be continuous seminorms on $X$, $\sn\le c\norm{\cdot}$, and $f\in X^*$.
\begin{enumerate}[label=\textup{(\alph*)}]
\item If $\sn^*(f)<+\infty$, then $\abs{\dual fw}\le\sn^*(f)\,\sn(w)$ for all $w\in X$.
\item $\norm f_{X^*}\le c\,\sn^*(f)$; in particular, $\sn^*(f)=0$ only for $f=0$.
\item If $\sn\le\sq$, then $\sq^*\le\sn^*$.
\item If $\sn=\sn_K$, then $\sn^*(f)\le1$ for each $f\in K$.
\item Let $\sn$ be compact, let $Z_\sn$ be the completion of $X/\{\sn=0\}$ with respect to $\sn$ and
let $i_\sn\colon X\to Z_\sn$ be the canonical map. Then $i_\sn$ is a compact linear operator with dense
range, $Z_\sn$ is separable, $i_\sn^*$ is injective, its range is $\{f\in X^*:\sn^*(f)<+\infty\}$, and
$\norm{\zeta}_{Z_\sn^*}=\sn^*(i_\sn^*\zeta)$ for all $\zeta\in Z_\sn^*$.
\end{enumerate}
\end{lemma}

\begin{proof}
(a) We apply the definition to $\pm w/\sn(w)$ if $\sn(w)>0$ and to $tw$, $t\in\R$, if $\sn(w)=0$.
Statements (b)--(d) follow from the definition. (e) By the proof of
Lemma~\ref{lem:compact-seminorm}, $i_\sn$ is compact and has dense range; hence $Z_\sn$ is separable,
$i_\sn^*$ is injective and $\sn^*(i_\sn^*\zeta)=\norm\zeta$. If $\sn^*(f)<+\infty$, then, by (a), $f$
induces a bounded functional on $X/\{\sn=0\}$, whose extension $\zeta\in Z_\sn^*$ satisfies
$i_\sn^*\zeta=f$.
\end{proof}

\begin{lemma}\label{lem:operations}
Let $X$ be a Banach space.
\begin{enumerate}[label=\textup{(\alph*)}]
\item If $\sn_k$, $k\in\N$, are compact seminorms, $\sn_k\le M_k\norm{\cdot}$, and $c_k\ge0$ satisfy
$\sum_kc_kM_k<+\infty$, then $\sum_kc_k\sn_k$ is a compact seminorm. In particular, finite sums of
compact seminorms are compact.
\item If the sets $K_k\subset X^*$, $k\in\N$, are norm compact and $\sup_{f\in K_k}\norm f\to0$ as
$k\to+\infty$, then $K=\{0\}\cup\bigcup_kK_k$ is norm compact. Thus $\sup_k\sn_{K_k}=\sn_K$ is a
compact seminorm.
\item Let $\sn=\sn_K$ be compact and let $\{g_1,\dots,g_n\}\subset K$ be an $\eps$-net of $K$. Then
$\sn(w)\le\max_{1\le j\le n}\abs{\dual{g_j}w}+\eps\norm w$ for all $w\in X$.
\end{enumerate}
\end{lemma}

\begin{proof}
(a) By a diagonal argument, a bounded sequence has a subsequence $(u_n)$ that is a Cauchy sequence
with respect to each $\sn_k$, and
$\sum_{k>k_0}c_k\sn_k(u_n-u_l)\le2\sup_n\norm{u_n}\sum_{k>k_0}c_kM_k$. Statements (b) and (c) are
obvious.
\end{proof}

\subsection{Classes of operators, semibounded variation and compact moduli}\label{ss:classes}
We recall the classes of operators of monotone type and Dubinskii's condition, and introduce its
two-sided strengthening in the dual seminorm.

\begin{definition}\label{def:classes}
Let $X$ be a Banach space. An operator $A\colon X\to X^*$ is called
\emph{monotone} if $\dual{Au-Av}{u-v}\ge0$ for all $u,v\in X$;
\emph{radially continuous} if the function $t\mapsto\dual{A(u+tw)}{w}$ is continuous on $[0,1]$ for all
$u,w\in X$;
\emph{demicontinuous} if $u_n\to u$ implies $Au_n\wstar Au$;
\emph{weak-to-strong continuous} if $u_n\weak u$ implies $Au_n\to Au$ in $X^*$;
\emph{pseudomonotone} if $u_n\weak u$ and $\limsup_n\dual{Au_n}{u_n-u}\le0$ imply
$\liminf_n\dual{Au_n}{u_n-v}\ge\dual{Au}{u-v}$ for all $v\in X$;
\emph{of class $(S)_+$} if $u_n\weak u$ and $\limsup_n\dual{Au_n}{u_n-u}\le0$ imply $u_n\to u$.
A map $A$ from $X$ into a metric space $(M,d)$ is weak-to-strong continuous if $u_n\weak u$ implies
$d(Au_n,Au)\to0$.
\end{definition}

Weak-to-strong continuous operators are called completely continuous in \cite{Browder1963} and
strongly continuous in \cite{Vainberg1964,GajewskiGrogerZacharias1974,Zeidler1990}. Following
\cite{Vainberg1973,Kasyanov2010thesis}, we call $A$ \emph{semimonotone} if $A=A_0+A_1$, where $A_0$ is
monotone and $A_1$ is weak-to-strong continuous; this is the class considered in
\cite{Browder1963}. For a multivalued map $A\colon X\to2^{X^*}$ with nonempty values we set
$[A(u),w]_+=\sup_{d\in A(u)}\dual dw$ and $[A(u),w]_-=\inf_{d\in A(u)}\dual dw$.

\begin{definition}[Dubinskii \cite{Dubinskii1968}]\label{def:sbv}
Let $\sn$ be a compact seminorm on $X$. An operator $A\colon X\to X^*$ has \emph{semibounded variation
with respect to $\sn$} if for each $R>0$ there exists $C_R\in\cN$ such that
\begin{equation}\label{eq:sbv}
 \dual{Au-Av}{u-v}\ \ge\ -C_R\bigl(\sn(u-v)\bigr)\qquad\text{for all }u,v\in B_R .
\end{equation}
We say that $A$ has \emph{semibounded variation} if this holds for some $\sn$, and
\emph{two-sided} semibounded variation if \eqref{eq:sbv} holds for $A$ and $-A$, i.e.,
$\abs{\dual{Au-Av}{u-v}}\le C_R(\sn(u-v))$ on $B_R$.
\end{definition}

Let $W$ be a Banach space continuously embedded in $X$. A seminorm $\sn$ on $X$ is
\emph{$W$-admissible} if it is continuous on $X$ and its restriction to $W$ is a compact seminorm on
$W$. Following \cite{KasyanovMelnik2008,Kasyanov2010thesis}, we say that $A$ has
\emph{$(X;W)$-semibounded variation} if \eqref{eq:sbv} holds for some $W$-admissible $\sn$ and all
$u,v\in X$ such that $\norm u_X,\norm v_X\le R$, and \emph{$(W;W)$-semibounded variation} if it holds
for all $u,v\in W$ such that $\norm u_W,\norm v_W\le R$. For a multivalued map
$A\colon X\to2^{X^*}$ inequality \eqref{eq:sbv} is replaced by
\begin{equation}\label{eq:sbv-multi}
 [A(u),u-v]_-\ \ge\ [A(v),u-v]_+-C_R\bigl(\sn(u-v)\bigr);
\end{equation}
the weaker variants with $[A(v),u-v]_-$ on the right-hand side and, respectively, with
$[A(u),u-v]_+$ on the left-hand side are called \emph{$N$-} and \emph{$V$-semibounded variation} in
\cite{Kasyanov2010thesis}.

\begin{remark}\label{rem:normalization}
In \cite{Solonukha1997,Kasyanov2010thesis} the function $C(R;\cdot)$ is real-valued and
$\tau^{-1}C(R;\tau r)\to0$ as $\tau\to0+$ for each $r\ge0$; replacing $C$ by $\max\{C,0\}$, we obtain
the same class. By Lemma~\ref{lem:moduli}(b), we may assume that $C_R$ is nondecreasing; then
\eqref{eq:sbv} remains valid for every compact seminorm $\sq\ge\sn$.
\end{remark}

\begin{definition}\label{def:CM}
An operator $A\colon X\to X^*$ has a \emph{compact modulus of continuity} if there exist a compact
seminorm $\sn$ on $X$ and moduli $\omega_R$, $R>0$, such that
\begin{equation}\label{eq:CM}
 \sn^*(Au-Av)\ \le\ \omega_R\bigl(\sn(u-v)\bigr)\qquad\text{for all }u,v\in B_R .
\end{equation}
By $\CM(X)$ we denote the set of all operators $A\colon X\to X^*$ with this property.
\end{definition}

By Lemmas~\ref{lem:dualsn}(a) and \ref{lem:moduli}(a), inequality \eqref{eq:CM} implies
\begin{equation}\label{eq:CM-pairing}
 \abs{\dual{Au-Av}{w}}\le\omega_R\bigl(\sn(u-v)\bigr)\,\sn(w)\qquad\text{for all }u,v\in B_R,\ w\in X,
\end{equation}
and therefore two-sided semibounded variation with $C_R(t)=t\,\tilde\omega_R(t)$. By
Lemma~\ref{lem:dualsn}(c), \eqref{eq:CM} remains valid with the same moduli for every compact seminorm
$\sq\ge\sn$.

\section{The compact modulus theorem}\label{sec:main}

We show that a weak-to-strong continuous map on a reflexive space is determined by countably many
functionals, which replaces hypothesis \textup{(H3)} of Theorem~\ref{thm:old}. Then we prove the
compact modulus theorem and derive its consequences for semibounded variation.

\subsection{Countable determination}\label{ss:countable}
For a separable space the next lemma is trivial, because then $X^*$ contains a sequence that separates
the points of $X$; in the general case we use a closing-off recursion. For $F\subset X^*$ we set
$F_\perp=\{w\in X:\dual fw=0\ \text{for all }f\in F\}$.

\begin{lemma}[countable determination]\label{lem:countable}
Let $X$ be a reflexive Banach space, let $(M,d)$ be a metric space and let $A\colon X\to M$ be a
weak-to-strong continuous map. Then:
\begin{enumerate}[label=\textup{(\alph*)}]
\item $A(B_R)$ is a bounded subset of $M$ for each $R>0$;
\item for all $R>0$ and $\eps>0$ there exists a countable set $F\subset X^*$ such that
$d(Au,Av)\le\eps$ whenever $u,v\in B_R$ and $u-v\in F_\perp$;
\item there exists a sequence $(f_k)_{k\in\N}$ in the unit ball of $X^*$ such that $Au=Av$ whenever
$\dual{f_k}{u-v}=0$ for all $k\in\N$.
\end{enumerate}
\end{lemma}

\begin{proof}
Bounded sequences in a reflexive space have weakly convergent subsequences.

(a) Otherwise $d(Au_n,Au_1)\to+\infty$ for some $u_n\in B_R$, whereas $Au_{n_j}\to Au$ if
$u_{n_j}\weak u$.

(b) By contradiction suppose that for some $R$, $\eps$ and each countable set $F\subset X^*$ there
exist $u,v\in B_R$ such that $u-v\in F_\perp$ and $d(Au,Av)>\eps$. Let $F_0=\emptyset$. Given a
countable set $F_n$, we choose $u_n,v_n\in B_R$ such that $u_n-v_n\in(F_n)_\perp$ and
$d(Au_n,Av_n)>\eps$. Since the space $Y_n=\spn\{u_0,v_0,\dots,u_n,v_n\}$ is finite-dimensional, the
Hahn--Banach theorem provides a countable set $G_n$ in the unit ball of $X^*$ such that
$\norm y=\sup_{g\in G_n}\abs{\dual gy}$ for all $y\in Y_n$. We set $F_{n+1}=F_n\cup G_n$,
$F_\infty=\bigcup_nF_n$, and denote by $Y$ the closure of $\bigcup_nY_n$. By continuity,
\begin{equation}\label{eq:norming}
 \norm y=\sup_{g\in F_\infty}\abs{\dual gy}\qquad\text{for all }y\in Y .
\end{equation}
Passing to a subsequence, we may assume that $u_{n_j}\weak u$ and $v_{n_j}\weak v$; then $u-v\in Y$,
because $Y$ is weakly closed. If $g\in F_m$ and $n_j\ge m$, then $u_{n_j}-v_{n_j}\in(F_m)_\perp$;
hence $\dual g{u-v}=0$, and \eqref{eq:norming} yields $u=v$. Therefore,
$d(Au_{n_j},Av_{n_j})\le d(Au_{n_j},Au)+d(Av,Av_{n_j})\to0$, a contradiction.

(c) Let $F$ be the union of the sets provided by (b) for $R=N$ and $\eps=1/m$, $N,m\in\N$, and let
$(f_k)$ be an enumeration of $\{f/\norm f:f\in F\setminus\{0\}\}$; if this set is empty, then $A$ is
constant. If $\dual{f_k}{u-v}=0$ for all $k$, then $u-v\in F_\perp$, and (b) gives
$d(Au,Av)\le1/m$ for all $m$.
\end{proof}

\begin{proposition}\label{prop:metric}
Let $X$ be a Banach space, $(M,d)$ a metric space and $A\colon X\to M$. Consider the statements:
\begin{enumerate}[label=\textup{(\roman*)}]
\item $A$ is weak-to-strong continuous;
\item there exist a compact seminorm $\sn_0$ on $X$ and moduli $\omega^0_R$, $R>0$, such that
\begin{equation}\label{eq:metric-modulus}
 d(Au,Av)\le\omega^0_R\bigl(\sn_0(u-v)\bigr)\qquad\text{for all }u,v\in B_R .
\end{equation}
\end{enumerate}
Then \textup{(ii)} implies \textup{(i)}, and \textup{(i)} implies \textup{(ii)} if $X$ is reflexive.
Moreover, \textup{(ii)} implies that $A(B_R)$ is totally bounded in $M$ for each $R>0$.
\end{proposition}

\begin{proof}
(ii)$\Rightarrow$(i). If $u_n\weak u$, then $\sn_0(u_n-u)\to0$ by
Lemma~\ref{lem:compact-seminorm}(d), and $d(Au_n,Au)\to0$ by \eqref{eq:metric-modulus}. Since
every sequence in $B_R$ has a Cauchy subsequence with respect to $\sn_0$, the pseudometric space
$(B_R,\sn_0)$ is totally bounded, and so is its image under the uniformly continuous map $A$.

(i)$\Rightarrow$(ii) for reflexive $X$. Let $(f_k)$ be the sequence from
Lemma~\ref{lem:countable}(c) and $\sn_0(w)=\sup_k2^{-k}\abs{\dual{f_k}w}$. By
Lemma~\ref{lem:operations}(b), $\sn_0$ is a compact seminorm, and $\sn_0(u-v)=0$ implies $Au=Av$.
The function
\[
 \omega^0_R(t)=\sup\bigl\{d(Au,Av):\ u,v\in B_R,\ \sn_0(u-v)\le t\bigr\},\qquad t\ge0,
\]
is finite by Lemma~\ref{lem:countable}(a), nondecreasing, and $\omega^0_R(0)=0$. If
$\omega_R^0(t)\not\to0$ as $t\to0+$, then there exist $\eps>0$ and $u_n,v_n\in B_R$ such that
$\sn_0(u_n-v_n)\to0$, $d(Au_n,Av_n)\ge\eps$, $u_n\weak u$ and $v_n\weak v$. Then
$\abs{\dual{f_k}{u-v}}\le2^k\lim_n\sn_0(u_n-v_n)=0$ for each $k$; hence $Au=Av$ and
$d(Au_n,Av_n)\le d(Au_n,Au)+d(Av,Av_n)\to0$, a contradiction.
\end{proof}

\subsection{The main theorem}\label{ss:main}
The following theorem is the main result of the paper. It upgrades the estimate of
Proposition~\ref{prop:metric} in the norm of $X^*$ to an estimate in the dual seminorm and identifies
the operators with this property as those of the form $i^*Bi$. For a compact linear operator
$i\colon X\to Z$ we set $K_R=\cl i(B_R)$; these sets are norm compact.

\begin{theorem}[compact modulus theorem]\label{thm:main}
Let $X$ be a Banach space and $A\colon X\to X^*$. The following statements are equivalent.
\begin{enumerate}[label=\textup{(\alph*)}]
\item There exist a compact seminorm $\sn_0$ on $X$ and moduli $\omega^0_R$ such that
$\norm{Au-Av}_{X^*}\le\omega^0_R(\sn_0(u-v))$ for all $u,v\in B_R$, $R>0$.
\item $A\in\CM(X)$, i.e., $A$ satisfies \eqref{eq:CM} with a compact seminorm $\sn$ and moduli
$\omega_R$.
\item $A=i^*Bi$, where $i\colon X\to Z$ is a compact linear operator into a Banach space $Z$ and $B$
is a map from a set $D\supset\bigcup_{R>0}K_R$ into $Z^*$ whose restriction to $K_R$ is demicontinuous
for each $R>0$.
\item $A=i^*Bi$ as in \textup{(c)}, where in addition $Z$ is separable, $i(X)$ is dense in $Z$, and
$B$ is uniformly continuous on each $K_R$ in the norms of $Z$ and $Z^*$.
\end{enumerate}
If these statements hold, then $A$ is weak-to-strong continuous and maps bounded sets into relatively
compact sets. Moreover, if \textup{(a)} holds with $\sn_0$ and $\omega^0_R$, then for each
$\gamma\in(0,1)$ there exist a compact seminorm $\sn\ge\sn_0$ and constants $c_R<+\infty$,
nondecreasing in $R$, such that
\begin{equation}\label{eq:gauge}
 \sn^*(Au-Av)\le c_R\,\norm{Au-Av}_{X^*}^{\gamma}\qquad\text{for all }u,v\in B_R,\ R>0,
\end{equation}
so that \textup{(b)} holds with this $\sn$ and $\omega_R=c_R(\omega^0_R)^\gamma$.
\end{theorem}

\begin{proof}
(b)$\Rightarrow$(a) follows from Lemma~\ref{lem:dualsn}(b).

(a)$\Rightarrow$(b) and \eqref{eq:gauge}. Let $\gamma\in(0,1)$, $D_N=\{Au-Av:u,v\in B_N\}$ and
$s_N=\sup\{\norm f:f\in D_N\}$, $N\in\N$. By Proposition~\ref{prop:metric}, $A(B_N)$ is relatively
compact in $X^*$; hence so is $D_N$, and $s_N<+\infty$. The map $\sigma\colon X^*\to X^*$,
$\sigma(f)=\norm f^{-\gamma}f$ for $f\ne0$, $\sigma(0)=0$, is continuous, because
$\norm{\sigma(f)}=\norm f^{1-\gamma}$. Therefore, the sets
$K_N'=c_N^{-1}\,\sigma(\cl D_N)$, where $c_N=2^N(1+s_N)$,
are norm compact, and $\sup_{g\in K_N'}\norm g\le2^{-N}$. Let $K^0$ be a norm compact generating set
of $\sn_0$. By Lemma~\ref{lem:operations}(b), the set $\cK=K^0\cup\{0\}\cup\bigcup_NK_N'$ is norm
compact; thus $\sn=\sn_\cK$ is a compact seminorm and $\sn\ge\sn_0$. Let $u,v\in B_R$,
$f=Au-Av\ne0$, and let $N$ be the least integer such that $N\ge R$. Then
$c_N^{-1}\norm f^{-\gamma}f\in K_N'\subset\cK$, and Lemma~\ref{lem:dualsn}(d) yields
$\sn^*(f)\le c_N\norm f^{\gamma}$, which is \eqref{eq:gauge} with $c_R=c_N$. Since $\sn_0\le\sn$, we
obtain $\sn^*(Au-Av)\le c_R\,\omega_R^0(\sn(u-v))^\gamma$.

(b)$\Rightarrow$(d). Replacing $\sn$ by $\max\{\sn,\abs{\dual{A0}{\cdot}}\}$, which does not affect
\eqref{eq:CM} by Lemma~\ref{lem:dualsn}(c), we may assume that $\sn^*(A0)\le1$; then
$\sn^*(Au)<+\infty$ for all $u\in X$. Let $Z=Z_\sn$ and $i=i_\sn$ be as in
Lemma~\ref{lem:dualsn}(e). For each $u\in X$ there exists a unique $\zeta_u\in Z^*$ such that
$i^*\zeta_u=Au$, and $\norm{\zeta_u-\zeta_v}_{Z^*}=\sn^*(Au-Av)$. If $iu=iv$, then $\sn(u-v)=0$ and
$\zeta_u=\zeta_v$ by \eqref{eq:CM}. Thus $B_0(iu)=\zeta_u$ is a well-defined map
$B_0\colon i(X)\to Z^*$, $i^*B_0i=A$, and
\[
 \norm{B_0(iu)-B_0(iv)}_{Z^*}=\sn^*(Au-Av)\le\omega_R\bigl(\norm{iu-iv}_Z\bigr)\qquad\text{for all }u,v\in B_R.
\]
Therefore, $B_0$ has a unique uniformly continuous extension from $i(B_R)$ to $K_R$. Since
$K_R\subset K_{R'}$ for $R\le R'$, these extensions are compatible and define the required map $B$ on
$D=\bigcup_RK_R$.

(d)$\Rightarrow$(c) is trivial.

(c)$\Rightarrow$(a). Let us prove that $\Psi=i^*\circ B\colon K_R\to X^*$ is norm continuous. Let
$z_n\to z$ in $K_R$. Then $\zeta_n:=Bz_n\wstar\zeta:=Bz$ in $Z^*$, and $(\zeta_n)$ is bounded by the
uniform boundedness principle. Hence the functions $\zeta_n-\zeta$ are equicontinuous and converge
to $0$ pointwise, and therefore uniformly on the compact set $K_1$, that is,
$\norm{i^*\zeta_n-i^*\zeta}_{X^*}=\sup_{u\in B_1}\abs{\dual{\zeta_n-\zeta}{iu}}\to0$. Since $\Psi$ is
uniformly continuous on the compact set $K_R$, the function
$\omega^0_R(t)=\sup\{\norm{\Psi z-\Psi z'}_{X^*}:z,z'\in K_R,\ \norm{z-z'}_Z\le t\}$
is a modulus, and $\norm{Au-Av}_{X^*}\le\omega^0_R(\norm{i(u-v)}_Z)$ for all $u,v\in B_R$, where
$\sn_0=\norm{i\,\cdot}_Z$ is a compact seminorm by Lemma~\ref{lem:compact-seminorm}.

The last statements follow from Proposition~\ref{prop:metric}.
\end{proof}

Theorem~\ref{thm:main} and Proposition~\ref{prop:metric} yield the following characterization.

\begin{theorem}\label{thm:reflexive}
Let $X$ be a reflexive Banach space. An operator $A\colon X\to X^*$ is weak-to-strong continuous if
and only if it has a compact modulus of continuity. In this case, for each $\gamma\in(0,1)$ the
seminorm $\sn$ can be chosen so that \eqref{eq:gauge} holds.
\end{theorem}

\subsection{Consequences for semibounded variation}\label{ss:sbv}
We return to Dubinskii's condition: the compact modulus theorem removes hypothesis \textup{(H3)} from
Theorem~\ref{thm:old} and yields its intrinsic form $A_0+i^*Bi$.

\begin{corollary}[Theorem~\ref{thm:old} without \textup{(H3)}]\label{cor:H3}
Let $X$ be a reflexive Banach space and let $A_1\colon X\to X^*$ be weak-to-strong continuous. Then
there exist a compact seminorm $\sn$ and moduli $\omega_R$ such that
\begin{equation}\label{eq:two-sided}
 \abs{\dual{A_1u-A_1v}{w}}\le\omega_R\bigl(\sn(u-v)\bigr)\,\sn(w)\qquad\text{for all }u,v\in B_R,\ w\in X.
\end{equation}
In particular, $A_1$ has two-sided semibounded variation, and $A_0+A_1$ has semibounded variation for
each $A_0\colon X\to2^{X^*}$ with semibounded variation. Thus every semimonotone operator on a
reflexive Banach space has semibounded variation.
\end{corollary}

\begin{proof}
Inequality \eqref{eq:two-sided} is \eqref{eq:CM-pairing}. The statement on sums is a particular case
of the following lemma.
\end{proof}

\begin{lemma}\label{lem:sum}
Let $X$ be a Banach space. If $A_0\colon X\to2^{X^*}$ has semibounded variation and $A_1\in\CM(X)$,
then $A_0+A_1$ has semibounded variation. More precisely, if $A_0$ satisfies \eqref{eq:sbv-multi}
with $\sn_1$ and nondecreasing functions $C_R$, and $A_1$ satisfies \eqref{eq:CM} with $\sn_2$ and
$\omega_R$, then $A_0+A_1$ satisfies \eqref{eq:sbv-multi} with $\sn_1+\sn_2$ and
$C_R(t)+t\,\tilde\omega_R(t)$. The same holds for $(X;W)$- and $(W;W)$-semibounded variation if $A_1$
satisfies \eqref{eq:CM} on the corresponding balls with a $W$-admissible seminorm.
\end{lemma}

\begin{proof}
Let $u,v\in B_R$, $w=u-v$ and $\sq=\sn_1+\sn_2$; this is a compact seminorm by
Lemma~\ref{lem:operations}(a). By \eqref{eq:CM-pairing} and the monotonicity of $C_R$ and
$\tilde\omega_R$,
\begin{align*}
 [A_0(u)+A_1u,w]_-&\ge[A_0(v),w]_+-C_R(\sn_1(w))+\dual{A_1v}{w}-\omega_R(\sn_2(w))\sn_2(w)\\
 &\ge[A_0(v)+A_1v,w]_+-C_R(\sq(w))-\sq(w)\,\tilde\omega_R(\sq(w)),
\end{align*}
and the function $t\mapsto C_R(t)+t\tilde\omega_R(t)$ belongs to $\cN$ by Lemma~\ref{lem:moduli}.
\end{proof}

\begin{remark}[on the original proof]\label{rem:thesis}
The proof of Theorem~\ref{thm:old} in \cite{Kasyanov2010thesis} uses the functionals
$S_R=\sn_{\sigma(D_R)}$ with $\gamma=\frac12$ and the norm $\norm{\cdot}'=S+\mu$, where $S$ is a
weighted sum of $S_N$, $N\in\N$, and $\mu$ is the seminorm from \textup{(H3)}; the proof of
\textup{(a)}$\Rightarrow$\textup{(b)} follows this construction with an arbitrary exponent. The new
elements are Lemma~\ref{lem:countable}, which replaces \textup{(H3)}, the estimate in the dual
seminorm, i.e., for all test elements $w$ and not only for $w=u-v$, the separation of the part of the
argument that does not use reflexivity, and the normalization by $1+s_N$, which covers operators that
are constant on a ball.
\end{remark}

\begin{corollary}[intrinsic form]\label{cor:intrinsic}
Let $X$ and $Z$ be Banach spaces, let $i\colon X\to Z$ be a compact linear operator and let
$B\colon Z\to Z^*$ be demicontinuous. Then $A_1=i^*Bi$ has a compact modulus of continuity.
Consequently, $A_0+i^*Bi$ has semibounded variation for each $A_0\colon X\to2^{X^*}$ with semibounded
variation, in particular, for each monotone $A_0$.
\end{corollary}

\begin{proof}
This is the implication (c)$\Rightarrow$(b) of Theorem~\ref{thm:main} combined with
Lemma~\ref{lem:sum}; a monotone map satisfies \eqref{eq:sbv-multi} with $C_R=0$ for every seminorm.
\end{proof}

Corollary~\ref{cor:intrinsic} contains the second statement of Theorem~\ref{thm:old}. By
Example~\ref{ex:demi}, the seminorm provided by the proof cannot in general be replaced by
$\norm{i\,\cdot}_Z$; for a norm continuous $B$ this is possible.

\begin{proposition}\label{prop:natural}
Under the assumptions of Corollary~\ref{cor:intrinsic} suppose also that the restriction of $B$ to
each $K_R$ is continuous from the norm of $Z$ to the norm of $Z^*$. Then
\begin{equation}\label{eq:natural}
 \abs{\dual{A_1u-A_1v}{w}}\le\omega_R\bigl(\norm{i(u-v)}_Z\bigr)\,\norm{iw}_Z\qquad\text{for all }u,v\in B_R,\ w\in X,
\end{equation}
where $\omega_R(t)=\sup\{\norm{Bz-Bz'}_{Z^*}:z,z'\in K_R,\ \norm{z-z'}_Z\le t\}$ is a modulus;
that is, $A_1$ satisfies \eqref{eq:CM} with $\sn=\norm{i\,\cdot}_Z$.
\end{proposition}

\begin{proof}
Since $B$ is uniformly continuous on the compact set $K_R$, $\omega_R$ is a modulus. For
$\sn=\norm{i\,\cdot}_Z$ and $\zeta\in Z^*$ we have
$\sn^*(i^*\zeta)=\sup\{\dual\zeta{iw}:\norm{iw}_Z\le1\}\le\norm\zeta_{Z^*}$. Therefore,
$\sn^*(A_1u-A_1v)\le\norm{B(iu)-B(iv)}_{Z^*}\le\omega_R(\norm{iu-iv}_Z)$, and \eqref{eq:natural}
follows from Lemma~\ref{lem:dualsn}(a).
\end{proof}

\section{Structural and quantitative properties}\label{sec:structure}

We examine what the compact modulus theorem implies beyond semibounded variation. We study the
admissible exponents in \eqref{eq:gauge}, a calculus for the class $\CM(X)$, a nonlinear inequality
of Peetre--Tartar type, the linear and the quadratic cases, and multivalued perturbations.

\subsection{Admissible exponents and calculus}\label{ss:calculus}
By Theorem~\ref{thm:main}, every exponent $\gamma<1$ is admissible in \eqref{eq:gauge}. We show that
$\gamma=1$ is not, and list the operations that preserve compact moduli of continuity and semibounded
variation.

\begin{proposition}\label{prop:gamma}
Let $H$ be a separable infinite-dimensional Hilbert space identified with its dual, and let
$T\in L(H)$ be compact, self-adjoint and injective.
\begin{enumerate}[label=\textup{(\alph*)}]
\item There exist no compact seminorm $\sn$ on $H$ and constant $c$ such that
$\sn^*(Tu-Tv)\le c\norm{Tu-Tv}$ on $B_1$.
\item If $T$ is positive, then $\sn=\norm{T^{1/2}\,\cdot}$ is a compact seminorm, and
$\sn^*(Tu-Tv)\le\sn(u-v)$ on $H$.
\end{enumerate}
\end{proposition}

\begin{proof}
(a) Suppose that such $\sn$ and $c$ exist. By linearity and Lemma~\ref{lem:dualsn}(a),
$\abs{(Tw,y)}\le c\norm{Tw}\,\sn(y)$ for all $w,y\in H$. Since the range of $T$ is dense, we obtain
$\norm y\le c\,\sn(y)$ for all $y\in H$, which is impossible for a compact seminorm on an
infinite-dimensional space. (b) The operator $T^{1/2}$ is compact, because
$\norm{T^{1/2}w_n}^2=(Tw_n,w_n)\to0$ whenever $w_n\weak0$, and
$(Tw,y)=(T^{1/2}w,T^{1/2}y)\le\norm{T^{1/2}w}$ if $\sn(y)\le1$.
\end{proof}

\begin{remark}\label{rem:eta}
The proof of Theorem~\ref{thm:main} uses only that $\sigma$ is continuous, vanishes at the origin and
is bounded on bounded sets. Hence $\norm f^\gamma$ in \eqref{eq:gauge} can be replaced by
$\eta(\norm f)$ for any continuous increasing function $\eta\colon[0,+\infty)\to[0,+\infty)$ such that
$\eta(0)=0$ and $\eta(s)/s\to+\infty$ as $s\to0+$, e.g., $\eta(s)=s\log(e+1/s)$; we set
$\sigma(f)=f/\eta(\norm f)$ and $c_N=2^N(1+\sup_{0<s\le s_N}s/\eta(s))$. Conversely, if
$\eta(s_k)/s_k$ is bounded for some sequence $s_k\to0+$, then the argument of
Proposition~\ref{prop:gamma}(a), applied to elements $w$ such that $\norm{Tw}=s_k$, excludes an
estimate $\sn^*(Tu-Tv)\le c\,\eta(\norm{Tu-Tv})$ on $B_1$. Thus the admissible gauges are exactly
those with $\eta(s)/s\to+\infty$.
\end{remark}

\begin{proposition}\label{prop:calculus}
Let $X$, $Y$ be Banach spaces.
\begin{enumerate}[label=\textup{(\alph*)}]
\item $\CM(X)$ is a linear space. If $A\in\CM(X)$ and $T\in L(Y,X)$, then $T^*AT\in\CM(Y)$.
\item If $A_n\in\CM(X)$ and $\sup_{u\in B_R}\norm{A_nu-Au}_{X^*}\to0$ for each $R>0$, then
$A\in\CM(X)$.
\item The operators $A\colon X\to2^{X^*}$ with semibounded variation form a convex cone, which is
invariant under addition of elements of $\CM(X)$. If $A$ has semibounded variation with respect to
$\sn$ and $T\in L(Y,X)$, then $T^*AT$ has semibounded variation with respect to $\sn\circ T$. If
single-valued operators $A_n$ satisfy \eqref{eq:sbv} with the same $\sn$ and $C_R$, and
$A_nu\wstar Au$ for each $u\in X$, then $A$ satisfies \eqref{eq:sbv} with $\sn$ and $C_R$.
\end{enumerate}
\end{proposition}

\begin{proof}
(a) Let $(\sn,(\omega_R))$ and $(\sn',(\omega_R'))$ be compact moduli of continuity of $A$ and $A'$.
For $\sq=\sn+\sn'$ we have $\sq^*\le\min\{\sn^*,\sn'^*\}$; hence
$\sq^*((A+A')u-(A+A')v)\le(\omega_R+\omega_R')(\sq(u-v))$. Further, $\sq=\sn\circ T$ is a compact
seminorm on $Y$ and $\sq^*(T^*f)\le\sn^*(f)$; therefore,
$\sq^*(T^*ATy-T^*ATy')\le\omega_{\norm TR}(\sq(y-y'))$ on the ball of radius $R$ of $Y$.

(b) Let $(\sn_n,(\omega^n_R))$ be compact moduli of continuity of $A_n$, $\sn_n\le M_n\norm{\cdot}$,
and $\eps_n(R)=\sup_{B_R}\norm{A_n-A}$. By Lemma~\ref{lem:operations}(a),
$\sn_0=\sum_n2^{-n}(1+M_n)^{-1}\sn_n$ is a compact seminorm, and Lemma~\ref{lem:dualsn}(b) yields
\[
 \norm{Au-Av}\le2\eps_n(R)+M_n\,\omega^n_R\bigl(2^n(1+M_n)\,\sn_0(u-v)\bigr)\qquad\text{for all }u,v\in B_R,\ n\in\N.
\]
The infimum over $n$ of the right-hand sides, as a function of $t=\sn_0(u-v)$, is nondecreasing,
vanishes at $t=0$ and tends to $0$ as $t\to0+$. Thus $A$ satisfies statement (a) of
Theorem~\ref{thm:main}.

(c) Sums, positive multiples and perturbations by elements of $\CM(X)$ are considered as in
Lemma~\ref{lem:sum}; the remaining two statements follow from the definitions.
\end{proof}

\subsection{A nonlinear inequality of Peetre--Tartar type}\label{ss:PT}
For a linear operator $A$, the estimate $\norm u\le c(\norm{Au}+\norm{Tu})$ with a compact operator
$T$ implies that $A$ has closed range and finite-dimensional kernel; this is the lemma of Peetre and
Tartar \cite{Peetre1961,Tartar2007}. We establish a nonlinear counterpart for operators that are
uniformly monotone up to a term controlled by a compact seminorm.

\begin{definition}\label{def:garding}
Let $\sn$ be a compact seminorm on $X$ and $s>1$. An operator $A\colon X\to X^*$ satisfies a
\emph{G\aa rding inequality of order $s$ with respect to $\sn$} if for each $R>0$ there exist $m_R>0$
and a nondecreasing function $C_R\colon[0,+\infty)\to[0,+\infty)$ such that
$C_R(0)=0=\lim_{t\to0+}C_R(t)$ and
\begin{equation}\label{eq:garding}
 \dual{Au-Av}{u-v}\ \ge\ m_R\norm{u-v}^s-C_R\bigl(\sn(u-v)\bigr)\qquad\text{for all }u,v\in B_R .
\end{equation}
\end{definition}

This holds for $A=A_0+A_1$ if $\dual{A_0u-A_0v}{u-v}\ge m_R\norm{u-v}^s$ on $B_R$ and $A_1$ has
semibounded variation with respect to $\sn$, in particular, for $A_1\in\CM(X)$ with
$C_R(t)=t\,\omega_R(t)$. Neither growth or coercivity conditions nor $C_R(t)=o(t)$ are required.

\begin{theorem}\label{thm:PT}
Let $X$ be a Banach space and let $A\colon X\to X^*$ satisfy \eqref{eq:garding}.
\begin{enumerate}[label=\textup{(\roman*)}]
\item\textup{(Stability.)} For all $u,v\in B_R$,
\begin{equation}\label{eq:PT}
 m_R\norm{u-v}^s\le\norm{Au-Av}_{X^*}\norm{u-v}+C_R\bigl(\sn(u-v)\bigr).
\end{equation}
\item\textup{(Properness.)} If $(u_n)$ is bounded and $(Au_n)$ converges in $X^*$, then $(u_n)$ has a
norm convergent subsequence. If, in addition, $A$ is demicontinuous, then $A(E)$ is closed for each
bounded closed set $E\subset X$, and $E\cap A^{-1}(F)$ is compact for each compact set $F\subset X^*$.
\item\textup{(Asymptotically determining functionals.)} Let $\cK$ be a generating set of $\sn$, and
let the functionals $g_1,\dots,g_n\in\cK$ form an $\eps$-net of $\cK$. If $u,v\in B_R$, $Au=Av$ and
$\dual{g_j}{u-v}=0$ for $j=1,\dots,n$, then $\norm{u-v}\le\bigl(C_R(2R\eps)/m_R\bigr)^{1/s}$.
\item\textup{(Determining functionals.)} Let $C_R(t)=L_Rt^s$ and $L_R\eps^s<m_R$. Then $u=v$ in
\textup{(iii)}. If, moreover, $s=2$, then for all $u,v\in B_R$
\begin{equation}\label{eq:lip-stab}
 \norm{u-v}\le K_1\norm{Au-Av}_{X^*}+K_2\max_{1\le j\le n}\abs{\dual{g_j}{u-v}},
\end{equation}
where $K_1=(m_R-L_R\eps^2)^{-1}$ and $K_2=2L_R\eps K_1+(L_RK_1)^{1/2}$. In particular, for each
$f\in X^*$ the map $u\mapsto(\dual{g_j}{u})_{j\le n}$ is a bi-Lipschitz homeomorphism of
$\{u\in B_R:Au=f\}$ onto a bounded subset of $\R^n$, which is compact if $A$ is demicontinuous.
\end{enumerate}
\end{theorem}

\begin{proof}
(i) follows from \eqref{eq:garding} and $\dual{Au-Av}{u-v}\le\norm{Au-Av}\norm{u-v}$.

(ii) Passing to a subsequence, we may assume that $u_n\in B_R$ is a Cauchy sequence with respect to
$\sn$. By \eqref{eq:PT},
$m_R\norm{u_n-u_l}^s\le2R\norm{Au_n-Au_l}+C_R(\sn(u_n-u_l))\to0$ as $n,l\to+\infty$. If $A$ is
demicontinuous, $u_n\in E$, $u_n\to u$ and $Au_n\to f$, then $u\in E$ and $Au=f$; the rest follows.

(iii) By Lemma~\ref{lem:operations}(c), $\sn(w)\le\max_j\abs{\dual{g_j}{w}}+\eps\norm w$. For $w=u-v$
as in the statement, \eqref{eq:PT} gives $m_R\norm w^s\le C_R(\eps\norm w)\le C_R(2R\eps)$.

(iv) The first statement follows from $m_R\norm w^s\le L_R\eps^s\norm w^s$. Let $s=2$, $w=u-v$,
$x=\norm w$, $a=\norm{Au-Av}$ and $G=\max_j\abs{\dual{g_j}{w}}$. Then \eqref{eq:PT} and
$\sn(w)\le G+\eps x$ yield $(m_R-L_R\eps^2)x^2\le(a+2L_R\eps G)x+L_RG^2$. Since
$\mu x^2\le\alpha x+\beta$ with $\mu>0$, $\alpha,\beta\ge0$ implies
$x\le\alpha/\mu+(\beta/\mu)^{1/2}$, we obtain \eqref{eq:lip-stab}. On the set $\{Au=f\}\cap B_R$ this
gives $K_2^{-1}\norm{u-v}\le\max_j\abs{\dual{g_j}{u-v}}\le(\max_j\norm{g_j})\norm{u-v}$; by
\textup{(ii)}, this set is compact if $A$ is demicontinuous.
\end{proof}

\begin{remark}\label{rem:PT}
Inequality \eqref{eq:PT} plays the role of the Peetre--Tartar estimate, and properness replaces the
closed range property. Finite sets of functionals that determine solutions are known as determining
modes in the theory of dissipative evolution equations
\cite{FoiasProdi1967,CockburnJonesTiti1997}. By Example~\ref{ex:fibre}, the Lipschitz condition in
\textup{(iv)} cannot be replaced by a H\"older condition.
\end{remark}

\subsection{Linear operators and the quadratic case}\label{ss:linear}
For bounded linear operators on a Hilbert space, semibounded variation is described in terms of the
symmetric part. For nonlinear operators we characterize the quadratic case $C_R(t)=c_Rt^2$ of
\eqref{eq:sbv}, which is the form taken by the local monotonicity condition of \cite{LiuRockner2010}
on sets where its coefficient is bounded.

\begin{proposition}\label{prop:linear}
Let $H$ be a real Hilbert space identified with its dual, let $A\in L(H)$ and
$S=\frac12(A+A^*)=S_+-S_-$, where $S_\pm$ are the positive and negative parts of $S$.
\begin{enumerate}[label=\textup{(\alph*)}]
\item $A$ has semibounded variation if and only if $S_-$ is compact. In this case
$\dual{Au-Av}{u-v}\ge-\sn(u-v)^2$ for all $u,v\in H$, where $\sn=\norm{S_-^{1/2}\,\cdot}$.
\item $A$ has two-sided semibounded variation if and only if $S$ is compact.
\item $A\in\CM(H)$ if and only if $A$ is compact.
\end{enumerate}
In particular, two-sided semibounded variation does not imply a compact modulus of continuity: every
skew-adjoint operator satisfies $\dual{Au-Av}{u-v}=0$.
\end{proposition}

\begin{proof}
(a) We have $(Aw,w)=(Sw,w)\ge-\norm{S_-^{1/2}w}^2$, and $S_-^{1/2}$ is compact if $S_-$ is compact.
Conversely, let $A$ have semibounded variation with respect to $\sn$, and suppose that $S_-$ is not
compact. Then there exists $\eps>0$ such that the spectral subspace $E$ of $S$ corresponding to
$(-\infty,-\eps]$ is infinite-dimensional, and $(Sw,w)\le-\eps\norm w^2$ on $E$. Let $(e_j)$ be an
orthonormal sequence in $E$ that is a Cauchy sequence with respect to $\sn$. For $w=e_j-e_l$ and
$u=\frac12w=-v$ we obtain $-2\eps\ge(Aw,w)=\dual{Au-Av}{u-v}\ge-C_1(\sn(e_j-e_l))\to0$, a
contradiction. Statement (b) follows from (a) applied to $A$ and $-A$. (c) A linear operator on a reflexive space is weak-to-strong
continuous if and only if it is compact; it remains to apply Theorem~\ref{thm:reflexive}.
\end{proof}

\begin{proposition}\label{prop:garding}
Let $X$ be a Banach space, let $\sn$ be a seminorm on $X$, $R>0$, $c\ge0$ and
$U_R=\{u\in X:\norm u<R\}$. Let $A\colon X\to X^*$ be such that for all $u,w\in X$ the function
$t\mapsto\dual{A(u+tw)}{w}$ is differentiable on $\R$, and let $a(u;w)$ be its derivative at $t=0$
\textup{(}so that $a(u;w)=\dual{A'(u)w}{w}$ if $A$ is G\^ateaux differentiable\textup{)}.
\begin{enumerate}[label=\textup{(\alph*)}]
\item $\dual{Au-Av}{u-v}\ge-c\,\sn(u-v)^2$ on $U_R$ if and only if $a(u;w)\ge-c\,\sn(w)^2$ for all
$u\in U_R$, $w\in X$.
\item Let $\sn(w)=\norm{Tw}_H$ for a bounded linear operator $T$ from $X$ into a Hilbert space $H$,
and let $\Lambda=T^*T\colon X\to X^*$. Then $\dual{Au-Av}{u-v}\ge-c\,\sn(u-v)^2$ on $U_R$ if and only
if $A+c\Lambda$ is monotone on $U_R$.
\end{enumerate}
\end{proposition}

\begin{proof}
(a) If the first inequality holds, $u\in U_R$, $w\in X$ and $t>0$ is sufficiently small, then
$t\,\dual{A(u+tw)-Au}{w}\ge-ct^2\sn(w)^2$; dividing by $t^2$ and passing to the limit as $t\to0+$, we
obtain $a(u;w)\ge-c\,\sn(w)^2$. Conversely, for $u,v\in U_R$ and $w=u-v$ the function
$\varphi(t)=\dual{A(v+tw)}{w}$ satisfies $\varphi'(t)=a(v+tw;w)\ge-c\,\sn(w)^2$ on $[0,1]$, and
$\dual{Au-Av}{w}=\varphi(1)-\varphi(0)$. Statement (b) follows from $\dual{\Lambda w}{w}=\sn(w)^2$.
\end{proof}

Thus, for a compact operator $T$, an operator with quadratic semibounded variation with respect to
$\norm{T\cdot}_H$ is, on each ball, the difference of a monotone operator and a multiple of the
compact linear operator $\Lambda$. By Theorem~\ref{thm:nonlocal}, it need not be semimonotone on
the whole space.

\subsection{Linearization, pseudomonotonicity and multivalued perturbations}\label{ss:minty}
We record the mechanism by which semibounded variation enters existence proofs; it is essentially
due to Dubinskii \cite{Dubinskii1968}, and for multivalued maps see
\cite{Solonukha1997,Kasyanov2010thesis}. Then we extend the compact modulus of continuity to
compact-valued perturbations.

\begin{proposition}\label{prop:minty}
Let $X$ be a Banach space, $K\subset X$ a closed convex set, $f\in X^*$, and let
$A\colon X\to X^*$ be radially continuous and satisfy \eqref{eq:sbv} with a compact seminorm $\sn$
and nondecreasing $C_R\in\cN$.
\begin{enumerate}[label=\textup{(\alph*)}]
\item Let $u\in K$ and $R>\norm u$. Then $\dual{Au-f}{v-u}\ge0$ for all $v\in K$ if and only if
\begin{equation}\label{eq:minty}
 \dual{Av-f}{v-u}\ \ge\ -C_R\bigl(\sn(v-u)\bigr)\qquad\text{for all }v\in K\cap B_R .
\end{equation}
\item If $u_n\in K$ satisfy $\dual{Au_n-f_n}{v-u_n}\ge0$ for all $v\in K$, $u_n\weak u$ in $X$ and
$f_n\to f$ in $X^*$, then $\dual{Au-f}{v-u}\ge0$ for all $v\in K$.
\item $A$ is pseudomonotone.
\end{enumerate}
\end{proposition}

\begin{proof}
(a) If $u$ is a solution of the variational inequality, then
$\dual{Av-f}{v-u}\ge\dual{Av-Au}{v-u}\ge-C_R(\sn(v-u))$ for each $v\in K\cap B_R$. Conversely, let
\eqref{eq:minty} hold and $v\in K$. For small $t\in(0,1]$ the point $v_t=u+t(v-u)$
belongs to $K\cap B_R$, and \eqref{eq:minty} yields $\dual{Av_t-f}{v-u}\ge-C_R(t\,\sn(v-u))/t$.
We pass to the limit as $t\to0+$, using the radial continuity and $C_R\in\cN$.

(b) Let $R>\sup_n\norm{u_n}$; then $R>\norm u$ and $u\in K$. By (a),
$\dual{Av-f_n}{v-u_n}\ge-C_R(\sn(v-u_n))$ for all $v\in K\cap B_R$. Since $\sn(v-u_n)\to\sn(v-u)$ by
Lemma~\ref{lem:compact-seminorm}(d) and $C_R$ is continuous, we pass to the limit and apply (a) once
again.

(c) Let $u_n\weak u$, $\limsup_n\dual{Au_n}{u_n-u}\le0$, $v\in X$ and
$R>\sup_n\norm{u_n}+\norm u+\norm v$. By \eqref{eq:sbv},
$\dual{Au_n}{u_n-u}\ge\dual{Au}{u_n-u}-C_R(\sn(u_n-u))\to0$; hence $\dual{Au_n}{u_n-u}\to0$. For
$t\in(0,1]$ and $z=u+t(v-u)$ inequality \eqref{eq:sbv}, applied to $u_n$ and $z$, gives
\[
 t\,\dual{Au_n}{u-v}\ \ge\ -\dual{Au_n}{u_n-u}+\dual{Az}{u_n-u}+t\,\dual{Az}{u-v}-C_R\bigl(\sn(u_n-z)\bigr).
\]
Since $\sn(u_n-z)\to t\,\sn(v-u)$, we obtain
$\liminf_n\dual{Au_n}{u-v}\ge\dual{Az}{u-v}-C_R(t\,\sn(v-u))/t$, and the passage to the limit as
$t\to0+$ yields $\liminf_n\dual{Au_n}{u_n-v}=\liminf_n\dual{Au_n}{u-v}\ge\dual{Au}{u-v}$.
\end{proof}

Let $\cK(X^*)$ be the set of nonempty norm compact subsets of $X^*$ endowed with the Hausdorff metric
$d_H$.

\begin{proposition}\label{prop:multi}
Let $X$ be a reflexive Banach space and let $A_1\colon X\to\cK(X^*)$ be sequentially continuous from
the weak topology of $X$ to $d_H$. Then there exist a compact seminorm $\sn$ and moduli $\omega_R$
such that for all $u,v\in B_R$ and each $d\in A_1(u)$ there exists $e\in A_1(v)$ such that
$\sn^*(d-e)\le\omega_R(\sn(u-v))$. Consequently, for all $u,v\in B_R$ and $w\in X$,
\begin{equation}\label{eq:multi}
 \bigl\lvert[A_1(u),w]_+-[A_1(v),w]_+\bigr\rvert+\bigl\lvert[A_1(u),w]_--[A_1(v),w]_-\bigr\rvert
 \le2\,\omega_R\bigl(\sn(u-v)\bigr)\,\sn(w).
\end{equation}
In particular, $A_1$ and $-A_1$ have $N$- and $V$-semibounded variation, and $A_0+A_1$ has
$N$-semibounded variation whenever $A_0$ has.
\end{proposition}

\begin{proof}
By Proposition~\ref{prop:metric} with $M=\cK(X^*)$, there exist a compact seminorm $\sn_0$ and moduli
$\omega^0_R$ such that $d_H(A_1(u),A_1(v))\le\omega_R^0(\sn_0(u-v))$ on $B_R$, and the families
$\{A_1(u):u\in B_N\}$ are totally bounded in $\cK(X^*)$. Therefore, the sets
$\cA_N=\bigcup_{u\in B_N}A_1(u)$ are totally bounded in $X^*$: a finite $\eps$-net of the family
together with finite $\eps$-nets of its members provides a finite $2\eps$-net of $\cA_N$. Hence the
sets $D_N=\cA_N-\cA_N$ are relatively compact, and the construction from the proof of
Theorem~\ref{thm:main} with $\gamma=\frac12$ provides a compact seminorm $\sn\ge\sn_0$ and constants
$c_N$ such that $\sn^*(f)\le c_N\norm f^{1/2}$ for all $f\in D_N$. Let $u,v\in B_R$, $N\ge R$ and
$d\in A_1(u)$. Since $A_1(v)$ is compact, there exists $e\in A_1(v)$ such that
$\norm{d-e}\le d_H(A_1(u),A_1(v))$; thus
$\sn^*(d-e)\le c_N\,\omega^0_R(\sn(u-v))^{1/2}=:\omega_R(\sn(u-v))$. Then
$\dual dw\le[A_1(v),w]_++\omega_R(\sn(u-v))\sn(w)$ and
$\dual dw\ge[A_1(v),w]_--\omega_R(\sn(u-v))\sn(w)$. Taking the supremum and, respectively, the infimum
over $d$ and interchanging $u$ and $v$, we obtain \eqref{eq:multi}. The remaining statements follow
with $w=u-v$ as in Lemma~\ref{lem:sum}.
\end{proof}

Inequality \eqref{eq:sbv-multi}, with $[\cdot]_-$ on the left and $[\cdot]_+$ on the right,
cannot be obtained in this way.

\begin{proposition}\label{prop:single}
Let $A\colon X\to2^{X^*}$ have nonempty bounded values and satisfy \eqref{eq:sbv-multi} with a
continuous seminorm $\sn$ and functions $C_R\in\cN$. If for all $v,w\in X$ the function
$t\mapsto[A(v+tw),w]_-$ is upper semicontinuous from the right at $t=0$, in particular, if
$t\mapsto A(v+tw)$ is continuous at $t=0$ with respect to the Hausdorff distance, then $A$ is
single-valued.
\end{proposition}

\begin{proof}
Let $v,w\in X$ and $R>\norm v+\norm w$. For $t\in(0,1]$ inequality \eqref{eq:sbv-multi} with
$u=v+tw$ gives $[A(v+tw),w]_-\ge[A(v),w]_+-C_R(t\,\sn(w))/t$. Passing to the limit as $t\to0+$, we
obtain $[A(v),w]_-\ge[A(v),w]_+$. Hence all elements of $A(v)$ take the same value at each $w$.
\end{proof}

Thus the appropriate notions for continuous compact-valued perturbations are the $N$- and
$V$-variants, which are used for $\lambda_0$-pseudomonotone maps in \cite{Kasyanov2010thesis}.

\section{Sharpness and counterexamples}\label{sec:examples}

We show that the hypotheses of Sections~\ref{sec:main} and \ref{sec:structure} cannot be dropped and
that the classes of operators under consideration are different. The examples are constructed in
sequence spaces and for a nonlocal diffusion operator with a sharp H\"older threshold.

\subsection{Sharpness of the hypotheses}\label{ss:sharp}
The following examples concern the reflexivity of $X$ in Theorem~\ref{thm:reflexive}, the compactness
of $i$ and the continuity of $B$ in Corollary~\ref{cor:intrinsic}, and the choice of the seminorm in
Proposition~\ref{prop:natural}.

\begin{example}[reflexivity cannot be dropped]\label{ex:l1}
Let $X=\ell_1$, $X^*=\ell_\infty$ and $A=-J$, where $J\colon\ell_1\to\ell_\infty$ is the inclusion,
$\dual{Ju}{w}=\sum_ku_kw_k$. By Schur's theorem, $A$ is weak-to-strong continuous, and
$\dual{Au-Av}{u-v}=-\norm{u-v}_{\ell_2}^2$. Suppose that $A$ has semibounded variation with respect to
a compact seminorm $\sn$, and let $(e_{k_j})$ be a subsequence of the unit vectors that is a Cauchy
sequence with respect to $\sn$. For $u=\frac12(e_{k_j}-e_{k_l})=-v\in B_1$ we obtain
$2=\norm{u-v}_{\ell_2}^2\le C_1(\sn(e_{k_j}-e_{k_l}))\to0$ as $j,l\to+\infty$, a contradiction. Thus in
$\ell_1$ a weak-to-strong continuous operator, and all the more a semimonotone one, need not have
semibounded variation, and the ``only if'' part of Theorem~\ref{thm:reflexive} fails.
\end{example}

\begin{remark}[dual spaces]\label{rem:dual}
Let $X=Y^*$ for a separable Banach space $Y$, and let $A\colon X\to X^*$ be sequentially continuous
from the weak$^*$ topology of $X$ to the norm topology of $X^*$. Then $A$ satisfies statement
\textup{(a)} of Theorem~\ref{thm:main}; hence $A\in\CM(X)$. Indeed, if $(y_k)$ is dense in the unit
ball of $Y$, then $\sn_0(w)=\sup_k2^{-k}\abs{\dual w{y_k}}$ is a compact seminorm on $X$ that vanishes
only at $0$, bounded sequences in $X$ have weak$^*$ convergent subsequences, and the proof of
Proposition~\ref{prop:metric} applies with weak$^*$ convergence instead of weak convergence. For
$Y=c_0$ this is consistent with Example~\ref{ex:l1}: the operator $J$ is not weak$^*$-to-norm
continuous.
\end{remark}

\begin{example}[compactness of $i$ and continuity of $B$ cannot be dropped]\label{ex:sharp}
(a) Let $X=Z$ be an infinite-dimensional Hilbert space identified with its dual, let $i$ be the
identity and $B=-i$. Then $A=-I$ satisfies $\dual{Au-Av}{u-v}=-\norm{u-v}^2$, and the argument of
Example~\ref{ex:l1}, applied to an orthonormal sequence, shows that $A$ does not have semibounded
variation.

(b) Let $X=Z=\R$, let $i$ be the identity and $B(z)=-\sgn z$, $\sgn0=0$. Then $(Bu-Bv)(u-v)=-4t$ for
$u=t=-v$, $t>0$. Every seminorm on $\R$ is a multiple of $\abs{\cdot}$, and $C(2ct)=o(t)$ for
$C\in\cN$; thus $B$ does not have semibounded variation. In particular, a downward jump, or a
perturbation $u\mapsto-\partial j(u)$ by the Clarke subdifferential of a convex function with a kink,
is not covered by the results of Section~\ref{sec:main}; cf.\ Problem~\ref{prob:usc}.
\end{example}

\begin{example}[the natural seminorm may fail]\label{ex:demi}
Let $X=Z=\ell_2$, $i=\operatorname{diag}(1/k)$ and $B(z)=\sum_{k\ge1}\tau_k(\norm z)\,e_k$, where
\[
 \tau_k(s)=\max\bigl\{0,\ 1-2k(k+1)\abs{s-c_k}\bigr\},\qquad c_k=\frac{2k+1}{2k(k+1)},
\]
is a tent of height $1$ supported in $I_k=[\frac1{k+1},\frac1k]$. At most one term of the sum is
nonzero, and $B$ is norm continuous on $Z\setminus\{0\}$. If $z_n\to0$, then
$B(z_n)=\tau_{k_n}(\norm{z_n})e_{k_n}$ with $k_n\to+\infty$ or $B(z_n)=0$, so that
$B(z_n)\weak0=B(0)$; but $\norm{B(z)}=1$ whenever $\norm z=c_k$. Thus $B$ is demicontinuous and not
continuous, and the operator $A=i^*Bi$, $A(u)=\sum_kk^{-1}\tau_k(\norm{iu})e_k$, belongs to
$\CM(\ell_2)$ by Corollary~\ref{cor:intrinsic}.

\emph{The seminorm $\sn_0=\norm{i\,\cdot}$ is not admissible in \eqref{eq:CM}.} Here
$\sn_0^*(f)=(\sum_kk^2f_k^2)^{1/2}$. For $u^{(k)}=c_ke_1\in B_1$ we have $\norm{iu^{(k)}}=c_k$; hence
$A(u^{(k)})=k^{-1}e_k$ and $\sn_0^*(A(u^{(k)})-A(0))=1$, while $\sn_0(u^{(k)})=c_k\to0$. Moreover,
neither $A$ nor $-A$ has semibounded variation with respect to $\sn_0$. Indeed, let $k\ge2$,
$\eta_k=(k^{-2}-c_k^2)^{1/2}$ and $v^{(k)}_\pm=c_ke_1\pm\eta_kk\,e_k\in B_1$. Then
$\norm{iv^{(k)}_\pm}=1/k$ is an endpoint of $I_k$ and of $I_{k-1}$, so that $A(v^{(k)}_\pm)=0$, and
\[
 \dual{A(u^{(k)})-A(v^{(k)}_\pm)}{u^{(k)}-v^{(k)}_\pm}=\mp\eta_k=\mp\,\sn_0\bigl(u^{(k)}-v^{(k)}_\pm\bigr).
\]
Since $\eta_k\to0$, this is incompatible with \eqref{eq:sbv} for $A$ or $-A$ and any $C_1\in\cN$.

\emph{An admissible seminorm.} Let $\sq(w)=\sup_kk^{-1/2}\abs{w_k}$ and $\sn=\sn_0+\sq$; both
seminorms are compact by Lemma~\ref{lem:operations}. Then
\begin{equation}\label{eq:demi}
 \sn^*(Au-Av)\le3\,\sn(u-v)^{1/4}\qquad\text{for all }u,v\in\ell_2 .
\end{equation}
Indeed, $\sn^*(e_k)\le\sq^*(e_k)\le k^{1/2}$. Let $s=\norm{iu}$, $s'=\norm{iv}$ and
$\delta=\abs{s-s'}\le\sn_0(u-v)$. At most two coefficients of
$Au-Av=\sum_kk^{-1}(\tau_k(s)-\tau_k(s'))e_k$ are nonzero, and
$\abs{\tau_k(s)-\tau_k(s')}\le\min\{1,2k(k+1)\delta\}$. Since
$k^{-1/2}\min\{1,4k^2\delta\}\le(4\delta)^{1/4}$, which follows by considering the cases
$4k^2\delta\le1$ and $4k^2\delta>1$, we obtain $\sn^*(Au-Av)\le2(4\delta)^{1/4}\le3\delta^{1/4}$.
\end{example}

\subsection{Explicit moduli and sharpness of the quantitative statements}\label{ss:explicit}
For diagonal operators on $\ell_2$ the seminorm and the moduli of Theorem~\ref{thm:main} are
explicit. This gives the optimal exponent in \eqref{eq:sbv} for H\"older nonlinearities and shows
that the Lipschitz condition in Theorem~\ref{thm:PT}\textup{(iv)} is essential.

\begin{example}[diagonal operators]\label{ex:diag}
Let $X=\ell_2$ be identified with its dual, let $\lambda=(\lambda_k)\in\ell_2$, $\lambda_k>0$, and
let $\varphi\colon\R\to\R$ satisfy $\abs{\varphi(a)-\varphi(b)}\le\varpi(\abs{a-b})$ with a concave
modulus $\varpi$. The operator $A(u)=(\lambda_k\varphi(u_k))_{k\in\N}$ maps $\ell_2$ into $\ell_2$.
Let us set $\Lambda=\norm\lambda_{\ell_2}$, $r_k=\sum_{j\ge k}\lambda_j^2$, $\mu_k=(r_k/r_1)^{1/4}$ and
\[
 \sn(w)=\Bigl(\sum_k\mu_k^2w_k^2\Bigr)^{1/2},\qquad\text{so that}\qquad
 \sn^*(f)=\Bigl(\sum_k\mu_k^{-2}f_k^2\Bigr)^{1/2}.
\]
Since $\mu_k\to0$ monotonically, $\sn$ is a compact norm on $\ell_2$ and $\sn\le\norm{\cdot}$. Let us
prove that
\begin{equation}\label{eq:diag}
 \sn^*(Au-Av)\le\sqrt2\,\Lambda\,\varpi\bigl(\sn(u-v)/\sqrt2\bigr)\qquad\text{for all }u,v\in\ell_2 ,
\end{equation}
so that the compact modulus of continuity of $A$ does not depend on $R$ and is of the same type as
the modulus of $\varphi$. Let $w=u-v$ and $\nu_k=\lambda_k^2/\mu_k^2=\Lambda\lambda_k^2r_k^{-1/2}$.
Then
\[
 \sum_k\nu_k=\Lambda\sum_k\frac{r_k-r_{k+1}}{r_k^{1/2}}\le\Lambda\int_0^{r_1}\frac{dr}{r^{1/2}}=2\Lambda^2,
 \qquad \nu_k=\frac{\lambda_k^2r_1}{r_k}\,\mu_k^2\le\Lambda^2\mu_k^2 .
\]
The function $\Psi(\tau)=\varpi(\sqrt\tau)^2$ is concave, nondecreasing and $\Psi(0)=0$, because
$\varpi$ is an infimum of functions $r\mapsto a+br$ with $a,b\ge0$ and $\tau\mapsto(a+b\sqrt\tau)^2$ is
concave. For $N=\sum_k\nu_k$ Jensen's inequality and the monotonicity of $N\mapsto N\Psi(x/N)$ yield
\[
 \sn^*(Au-Av)^2\le\sum_k\nu_k\Psi(w_k^2)\le N\,\Psi\Bigl(\frac1N\sum_k\nu_kw_k^2\Bigr)
 \le N\,\Psi\Bigl(\frac{\Lambda^2\sn(w)^2}{N}\Bigr)\le2\Lambda^2\,\Psi\bigl(\sn(w)^2/2\bigr),
\]
which is \eqref{eq:diag}. For $\varpi(t)=Ht^\alpha$, $\alpha\in(0,1]$, we obtain
$\sn^*(Au-Av)\le2^{(1-\alpha)/2}H\Lambda\,\sn(u-v)^\alpha$; hence
$\abs{\dual{Au-Av}{u-v}}\le2^{(1-\alpha)/2}H\Lambda\,\sn(u-v)^{1+\alpha}$. The exponent $1+\alpha$ is
optimal: for $\varphi(s)=-\abs s^\alpha\sgn s$ and $u=te_1=-v$ we have
$\dual{Au-Av}{u-v}=-4\lambda_1t^{1+\alpha}$, so that \eqref{eq:sbv} cannot hold with any continuous
seminorm $\sq$ and a function $C_R(t)=O(t^\beta)$, $\beta>1+\alpha$.
\end{example}

\begin{example}[fibres of infinite dimension in the H\"older case]\label{ex:fibre}
Let $X=\ell_2$, $\alpha\in(0,1)$, $\beta>\frac1{2(1-\alpha)}$, $c_k=k^{-\beta}$,
$\lambda_k=c_k^{1-\alpha}$ and
$A(u)=u-\bigl(\lambda_k\abs{u_k}^\alpha\sgn u_k\bigr)_{k\in\N}$.
Since $\lambda\in\ell_2$ and the function $s\mapsto\abs s^\alpha\sgn s$ is H\"older continuous with
exponent $\alpha$ and constant $2^{1-\alpha}$, Example~\ref{ex:diag} shows that $A$ satisfies
\eqref{eq:garding} with $s=2$, $m_R=1$ and $C_R(t)=c\,t^{1+\alpha}$,
$c=2^{3(1-\alpha)/2}\norm\lambda_{\ell_2}$. The equation $s=\lambda_k\abs s^\alpha\sgn s$ has exactly
the solutions $s\in\{0,\pm c_k\}$; hence
$\mathcal F=\{u:Au=0\}=\bigl\{\sum_k\eps_kc_ke_k:\eps_k\in\{-1,0,1\}\bigr\}$.
In accordance with Theorem~\ref{thm:PT}(ii), $\mathcal F$ is compact. But for each $n$ it contains
$2^n$ points with mutual distances at least $c_n=n^{-\beta}$, so that its upper box-counting dimension
is infinite, and $\mathcal F$ is not bi-Lipschitz equivalent to a subset of $\R^n$. Consequently,
there exist no functionals $g_1,\dots,g_n\in X^*$ and constant $K$ such that
$\norm{u-v}\le K\max_j\abs{\dual{g_j}{u-v}}$ for all $u,v\in\mathcal F$. Hence the assumption
$C_R(t)=L_Rt^s$ in Theorem~\ref{thm:PT}(iv) cannot be weakened to $C_R(t)=L_Rt^{\theta}$ with
$\theta<s$, whereas statement \textup{(iii)} remains valid.
\end{example}

\subsection{Nonlocal diffusion: separation of the classes}\label{ss:nonlocal}
We consider the nonlocal diffusion operator of Chipot and Lovat
\cite{ChipotLovat1997,ChipotLovat1999} in an abstract form. It is of class $(S)_+$ for each continuous
coefficient, semimonotone only for a constant one, and it has semibounded variation exactly when the
modulus of continuity of the coefficient is $o(t^{1/2})$.

Let $X$ be an infinite-dimensional real Hilbert space, let $L\colon X\to X^*$ be the Riesz
isomorphism, $\dual{Lu}{w}=(u,w)$, let $\ell\in X^*\setminus\{0\}$, and let $a\colon\R\to[a_0,a_1]$ be
continuous, where $0<a_0\le a_1<+\infty$. We set
\begin{equation}\label{eq:Aa}
 A_a(u)=a\bigl(\ell(u)\bigr)\,Lu .
\end{equation}
For $X=H_0^1(\Omega)$ with $(u,w)=\int_\Omega\nabla u\cdot\nabla w\,dx$ and
$\ell(u)=\int_\Omega\kappa u\,dx$, $\kappa\in L_2(\Omega)\setminus\{0\}$, this is the operator
$u\mapsto-a(\int_\Omega\kappa u\,dx)\Delta u$. For a bounded interval $I$ let
$\varpi_{a,I}(t)=\sup\{\abs{a(r)-a(r')}:r,r'\in I,\ \abs{r-r'}\le t\}$.

\begin{theorem}\label{thm:nonlocal}
The following statements hold.
\begin{enumerate}[label=\textup{(\alph*)}]
\item $A_a$ is bounded, continuous, coercive, of class $(S)_+$ and pseudomonotone. It satisfies the
G\aa rding inequality
\begin{equation}\label{eq:Aa-garding}
 \dual{A_au-A_av}{u-v}\ge\frac{a_0}2\norm{u-v}^2-\frac{R^2}{2a_0}\,\varpi_{a,I_R}\bigl(\abs{\ell(u-v)}\bigr)^2
 \qquad\text{for all }u,v\in B_R,
\end{equation}
where $I_R=[-\norm\ell R,\norm\ell R]$.
\item If $a$ is not constant, then $A_a$ is not semimonotone, i.e., there exist no monotone operator
$M$ and weak-to-strong continuous operator $K$ such that $A_a=M+K$. Moreover, $A_a$ is not
weak-to-strong continuous for any $a$.
\item $A_a$ has semibounded variation if and only if
\begin{equation}\label{eq:little-holder}
 \varpi_{a,I}(t)=o\bigl(t^{1/2}\bigr)\quad\text{as }t\to0+\qquad\text{for each bounded interval }I .
\end{equation}
In this case \eqref{eq:sbv} holds with the compact seminorm $\sn=\abs{\ell(\cdot)}$ and the functions
$C_R=R^2\,\tilde\varpi_{a,I_R}^{\,2}/(4a_0)$.
\item For $a_\alpha(s)=1+\min\{\abs{s-1},1\}^{\alpha}$, $\alpha\in(0,1]$, the operator $A_{a_\alpha}$
has semibounded variation if and only if $\alpha>\frac12$; in this case $C_R(t)=R^2t^{2\alpha}/4$ is
admissible.
\end{enumerate}
\end{theorem}

\begin{proof}
Let $h\in X$ be the Riesz representative of $\ell$ and $e=h/\norm h^2$; then $\ell(e)=1$ and $e$ is
orthogonal to $\ker\ell$. Let $(z_k)$ be an orthonormal sequence in $\ker\ell$; then $z_k\weak0$. For
$u,v\in X$ and $w=u-v$ the following identity holds:
\begin{equation}\label{eq:Aa-id}
 \dual{A_au-A_av}{w}=a(\ell(u))\norm w^2+\bigl(a(\ell(u))-a(\ell(v))\bigr)(v,w).
\end{equation}

(a) The boundedness and continuity are clear, and $\dual{A_au}{u}\ge a_0\norm u^2$. If $u_n\weak u$
and $\limsup_n\dual{A_au_n}{u_n-u}\le0$, then
$a_0\norm{u_n-u}^2\le\dual{A_au_n}{u_n-u}-a(\ell(u_n))\,(u,u_n-u)$,
and the upper limit of the right-hand side is nonpositive; thus $u_n\to u$. A continuous operator of
class $(S)_+$ is pseudomonotone. For $u,v\in B_R$ identity \eqref{eq:Aa-id} and Young's inequality
yield
$\dual{A_au-A_av}{w}\ge a_0\norm w^2-\varpi R\norm w\ge\frac{a_0}2\norm w^2-\frac{R^2}{2a_0}\varpi^2$,
where $\varpi=\varpi_{a,I_R}(\abs{\ell(w)})$.

(b) Let $\alpha_j=a(r_j)$, $j=1,2$, $\alpha_1\ne\alpha_2$, and for $\sigma,\sigma'\in\R$ let
$u_k=r_1e+\sigma z_k$, $v_k=r_2e+\sigma'z_k$. Then
\[
 \dual{A_au_k-A_av_k}{u_k-v_k}=c_*+q(\sigma,\sigma'),\qquad
 q(\sigma,\sigma')=(\alpha_1\sigma-\alpha_2\sigma')(\sigma-\sigma'),
\]
where $c_*=(\alpha_1r_1-\alpha_2r_2)(r_1-r_2)\norm e^2$. If $A_a=M+K$ as in the statement, then
$Ku_k\to K(r_1e)$, $Kv_k\to K(r_2e)$ and $u_k-v_k\weak(r_1-r_2)e$, so that
$\dual{Ku_k-Kv_k}{u_k-v_k}$ converges to a number $\varkappa$ that does not depend on $\sigma$,
$\sigma'$. The monotonicity of $M$ yields $c_*+q(\sigma,\sigma')-\varkappa\ge0$ for all $\sigma$,
$\sigma'$. This is impossible, because $q$ is a quadratic form and
$q\bigl(\tfrac{\alpha_1+\alpha_2}{2\alpha_1},1\bigr)=-(\alpha_1-\alpha_2)^2/(4\alpha_1)<0$. Finally,
$z_k\weak0$ and $\norm{A_az_k}=a(0)$; thus $A_a$ is not weak-to-strong continuous.

(c) \emph{Sufficiency.} As in (a), for $u,v\in B_R$ we obtain
$\dual{A_au-A_av}{w}\ge a_0\norm w^2-\varpi R\norm w\ge-R^2\varpi^2/(4a_0)$, and
$\tilde\varpi_{a,I_R}(t)^2\le\varpi_{a,I_R}(2t)^2=o(t)$ by Lemma~\ref{lem:moduli}(a).

\emph{Necessity.} Let $A_a$ satisfy \eqref{eq:sbv} with a compact seminorm $\sn$ and nondecreasing
functions $C_R\in\cN$. Let us fix a bounded interval $I$ and set $\rho_0=1+\sup_{r\in I}\abs r$,
$t_0=(a_1-a_0)/(2a_0)$ and $R=(\rho_0^2\norm e^2+(1+t_0)^2)^{1/2}$. For $r_0\in I$ and
$0<\abs\tau\le1$ let $a_u=a(r_0+\tau)$, $\Delta=a(r_0+\tau)-a(r_0)$, $t=\Delta/(2a_u)$ and
\[
 v=r_0e-z_k,\qquad u=(r_0+\tau)e+(t-1)z_k,\qquad w=u-v=\tau e+tz_k .
\]
Then $\ell(v)=r_0$, $\ell(u)=r_0+\tau$, $\abs t\le t_0$ and $u,v\in B_R$. By \eqref{eq:Aa-id},
\[
 \dual{A_au-A_av}{w}=a_u(\tau^2\norm e^2+t^2)+\Delta(r_0\tau\norm e^2-t)
 =a_u\tau^2\norm e^2+\Delta r_0\tau\norm e^2-\frac{\Delta^2}{4a_u}.
\]
On the other hand, $\dual{A_au-A_av}{w}\ge-C_R(\sn(w))\ge-C_R(\abs\tau\sn(e)+t_0\sn(z_k))$. Passing
to the limit as $k\to+\infty$ and using that $\sn(z_k)\to0$ by Lemma~\ref{lem:compact-seminorm}(d),
we obtain
\[
 \frac{\Delta^2}{4a_1}\le a_1\tau^2\norm e^2+\abs\Delta\,\rho_0\abs\tau\norm e^2+C_R\bigl(\abs\tau\sn(e)\bigr).
\]
Let $D(\tau)=\sup_{r_0\in I}\abs{a(r_0+\tau)-a(r_0)}$; then $D(\tau)\to0$ as $\tau\to0$, and taking
the supremum over $r_0\in I$ we get $D(\tau)^2=o(\abs\tau)$. Since
$\varpi_{a,I}(t)\le\sup_{\abs\tau\le t}D(\tau)$, condition \eqref{eq:little-holder} follows.

(d) We have $\abs{a_\alpha(r)-a_\alpha(r')}\le\abs{r-r'}^\alpha$ with equality for $r'=1$,
$\abs{r-1}\le1$. Thus \eqref{eq:little-holder} holds if and only if $\alpha>\frac12$, and for such
$\alpha$ the computation in (c) gives $C_R(t)=R^2t^{2\alpha}/4$, because $a_0=1$.
\end{proof}

\begin{remark}\label{rem:classes}
Theorem~\ref{thm:nonlocal} separates the classes considered in this paper within the continuous,
bounded, coercive operators on a Hilbert space:
\[
 \{\text{semimonotone}\}\ \subsetneq\ \{\text{semibounded variation}\}\ \subsetneq\ \{\text{pseudomonotone}\}.
\]
The inclusions are Corollary~\ref{cor:H3} and Proposition~\ref{prop:minty}(c). The operator $A_a$
with a nonconstant Lipschitz function $a$ belongs to the second class but not to the first one; by
Proposition~\ref{prop:garding}(b), it is nevertheless semimonotone on each ball, because
$A_a+c_R\,\ell\otimes\ell$ is monotone on $B_R$ for $c_R=R^2\operatorname{Lip}(a)^2/(4a_0)$. The
operator $A_{a_\alpha}$ with $\alpha\le\frac12$ belongs to the third class but not to the second one.
The G\aa rding inequality \eqref{eq:Aa-garding}, and therefore Theorem~\ref{thm:PT}, holds for each
continuous $a$, since Definition~\ref{def:garding} does not require $C_R(t)=o(t)$. The equation
$A_au=f$ is equivalent to $u=L^{-1}f/a(r)$, where $r\,a(r)=\ell(L^{-1}f)$.
\end{remark}

In a finite-dimensional space every continuous operator belongs to $\CM(X)$. The next example shows
that the first inclusion in Remark~\ref{rem:classes} is strict already in dimension one.

\begin{example}[semibounded variation without semimonotonicity in dimension one]\label{ex:sawtooth}
Let $x_1=0$, $x_{k+1}=x_k+k^{-2}$, $x_\infty=\lim_kx_k$, and let $A\colon\R\to\R$ be defined by
\[
 A(u)=k^{-1}-k(u-x_k)\quad\text{for }u\in[x_k,x_{k+1}),\ k\in\N,\qquad A(u)=0\quad\text{for }u<0\text{ and }u\ge x_\infty .
\]
On $[x_k,x_{k+1})$ the function $A$ decreases from $k^{-1}$ to $0$ with slope $-k$, and it has an
upward jump of size $(k+1)^{-1}$ at $x_{k+1}$. Let $v<u$ and $t=u-v$. If $v\in[x_k,x_{k+1})$, then
either $u$ belongs to the same interval and $A(u)-A(v)=-kt$ with $kt\le k^{-1}$, or $u\ge x_{k+1}$
and $A(u)-A(v)\ge-A(v)=-k(x_{k+1}-v)\ge-\min\{kt,k^{-1}\}$; in both cases $A(u)-A(v)\ge-\sqrt t$. The
same inequality holds trivially if $v<0$ or $v\ge x_\infty$. Therefore,
$(A(u)-A(v))(u-v)\ge-\abs{u-v}^{3/2}$ for all $u,v\in\R$,
and $A$ has semibounded variation. However, $A$ is not the sum of a nondecreasing function $M$ and a
continuous function: $M$ would have a jump of size $(k+1)^{-1}$ at each $x_{k+1}$, so that
$M(x_\infty)-M(0)\ge\sum_k(k+1)^{-1}=+\infty$.
\end{example}

\section{Bochner spaces: what spatial compactness does and does not give}\label{sec:bochner}

For evolution problems the lower-order terms act in $L_p(S;V)$, which is not compactly embedded in
$L_p(S;H)$. We show that Nemytskii operators of natural growth have a compact modulus of continuity
on the space $W$ of functions with a time derivative, whereas on balls of $L_p(S;V)$ semibounded
variation imposes a condition on the nonlinearity at infinity, which for superposition operators is
also sufficient.

\subsection{The setting and semibounded variation on \texorpdfstring{$W$}{W}}\label{ss:WW}
On $W$ continuity and growth of the nonlinearity suffice. We use the standard setting of evolution
problems; see, e.g., \cite{GajewskiGrogerZacharias1974}.

Let $(V;H;V^*)$ be an evolution triple: $V$ is a separable reflexive Banach space densely and
continuously embedded in the Hilbert space $H$. Let $S=(0,T)$, $1<p<+\infty$, $p'=p/(p-1)$, and
\[
 X=L_p(S;V),\quad X^*=L_{p'}(S;V^*),\quad W=\{y\in X:\ y'\in X^*\},\quad\norm y_W=\norm y_X+\norm{y'}_{X^*}.
\]
Let $Y$ be a Banach space such that $V\subset Y$ continuously, and suppose that
\begin{equation}\label{eq:K}
 \text{the embedding }W\subset L_p(S;Y)\text{ is compact.}
\end{equation}
By the Aubin--Lions--Simon theorem \cite{Lions1969,Simon1987}, condition \eqref{eq:K} holds if
$V\subset Y$ compactly and $Y\subset V^*$ continuously, in particular, for $Y=H$ if $V$ is compactly
embedded in $H$. On the contrary, $X$ is never compactly embedded in $L_p(S;Y)$ unless $V=\{0\}$:
for $v_0\ne0$ the functions $y_n(t)=\sin(nt)\,v_0$ converge weakly to $0$ in $X$, but not in the norm
of $L_p(S;Y)$.

Let $b\colon Y\to Y^*$ be continuous,
\begin{equation}\label{eq:b-growth}
 \norm{b(y)}_{Y^*}\le c_b\bigl(1+\norm y_Y^{p-1}\bigr)\qquad\text{for all }y\in Y,
\end{equation}
and let $(\cB y)(t)=b(y(t))$. We set $\dual{\eta}{w}=\int_S\dual{\eta(t)}{w(t)}\,dt$ for
$\eta\in L_{p'}(S;Y^*)$, $w\in L_p(S;Y)$.

\begin{lemma}\label{lem:nemytskii}
$\cB$ is a continuous map from $L_p(S;Y)$ into $L_{p'}(S;Y^*)$.
\end{lemma}

\begin{proof}
The function $b\circ y$ is strongly measurable as an a.e.\ limit of simple functions, and
$\norm{b(y(t))}^{p'}\le2^{p'}c_b^{p'}(1+\norm{y(t)}^p)$ by \eqref{eq:b-growth}. If $y_n\to y$ in
$L_p(S;Y)$, then each subsequence has a further subsequence that converges a.e.\ on $S$ and is
dominated by a function from $L_p(S)$, and the dominated convergence theorem applies.
\end{proof}

\begin{example}[no weak continuity on $X$]\label{ex:noweak}
Let $e^*\in Y^*$ and $v_0\in V$ be such that $\dual{e^*}{v_0}=1$, and let
$b(y)=\min\{\abs{\dual{e^*}{y}},1\}\,e^*$. For $y_n(t)=\sin(nt)v_0\weak0$ in $X$ we have
$\dual{\cB y_n}{w}\to\frac2\pi\int_S\dual{e^*}{w(t)}\,dt$ for all $w\in X$, whereas $\cB(0)=0$. Thus
$\cB\colon X\to X^*$ is not even continuous from the weak to the weak$^*$ topology, and neither
Theorem~\ref{thm:old} nor Theorem~\ref{thm:reflexive} applies on $X$.
\end{example}

\begin{theorem}\label{thm:WW}
Let \eqref{eq:K} and \eqref{eq:b-growth} hold. Then the restriction of $\cB$ to $W$ has a compact
modulus of continuity with respect to the seminorm $\norm{\cdot}_{L_p(S;Y)}$: for each $R>0$ there
exists a modulus $\omega_R$ such that
\begin{equation}\label{eq:WW}
 \abs{\dual{\cB u-\cB v}{w}}\le\omega_R\bigl(\norm{u-v}_{L_p(S;Y)}\bigr)\,\norm w_{L_p(S;Y)}
\end{equation}
for all $u,v\in W$ such that $\norm u_W,\norm v_W\le R$ and all $w\in L_p(S;Y)$. In particular, $\cB$
has two-sided $(W;W)$-semibounded variation, and $\cA_0+\cB$ has $(W;W)$-semibounded variation for
each $\cA_0\colon X\to2^{X^*}$ with $(W;W)$-semibounded variation, e.g., for each monotone $\cA_0$.
\end{theorem}

\begin{proof}
Let $Z=L_p(S;Y)$ and let $i\colon W\to Z$ be the embedding, which is compact by \eqref{eq:K}. By
Lemma~\ref{lem:nemytskii}, $\cB$ is a norm continuous map from $Z$ into $L_{p'}(S;Y^*)\subset Z^*$,
and the restriction of $\cB$ to $W$, considered as a map into $W^*$, is $i^*\cB i$. It remains to
apply Proposition~\ref{prop:natural} and Lemma~\ref{lem:sum} in the Banach space $W$; here $\omega_R$
is the modulus of continuity of $\cB$ on the closure in $Z$ of the ball of radius $R$ of $W$.
\end{proof}

\subsection{The obstruction on balls of \texorpdfstring{$X$}{X} and a sufficient condition}\label{ss:XW}
An inequality of the form \eqref{eq:sbv} on balls of $X$ implies, for every seminorm, a condition on
$b$ at all scales. We prove this necessary condition and a matching sufficient one.

\begin{theorem}\label{thm:obstruction}
Let \eqref{eq:b-growth} hold. Let $\sn$ be a seminorm on $X$ such that $\sn\le c_\sn\norm{\cdot}_X$,
let $R>0$, and let $C\colon[0,+\infty)\to[0,+\infty)$ be nondecreasing, $C(t)/t\to0$ as $t\to0+$.
Suppose that
\begin{equation}\label{eq:XW-hyp}
 \dual{\cB u-\cB v}{u-v}\ge-C\bigl(\sn(u-v)\bigr)\qquad\text{for all }u,v\in X\text{ such that }\norm u_X,\norm v_X\le R .
\end{equation}
Then for $\theta(\tau)=\sup_{0<s\le\tau}C(s)/s$ the following inequality holds:
\begin{equation}\label{eq:AUC}
 \dual{b(v)-b(w)}{v-w}\ \ge\ -c_\sn R^{1-p}\,\theta\Bigl(\frac{c_\sn R\norm{v-w}_V}{\rho}\Bigr)\,\rho^{p-1}\norm{v-w}_V
\end{equation}
for all $v,w\in V$ such that $\rho:=\max\{\norm v_V,\norm w_V\}\ge RT^{-1/p}$.

More generally, let $p\ge2$ and let $A_0\colon V\to V^*$ induce an operator
$(\cA_0y)(t)=A_0(y(t))$ from $X$ to $X^*$ and satisfy
$\dual{A_0v-A_0w}{v-w}\le c_1(\norm v_V+\norm w_V)^{p-2}\norm{v-w}_V^2$ for all $v,w\in V$. If
\eqref{eq:XW-hyp} holds with $\cA_0+\cB$ instead of $\cB$ and $c_\sn>0$, then \eqref{eq:AUC} holds
with $\theta(\tau)$ replaced by $\theta(\tau)+2^{p-2}c_1R^{p-2}c_\sn^{-2}\,\tau$.
\end{theorem}

\begin{proof}
Let $E\subset S$ be a measurable set such that $\abs E=R^p\rho^{-p}\le T$, and let $u=1_Ev$,
$\tilde u=1_Ew$. Then $\norm u_X=\abs E^{1/p}\norm v_V\le R$ and $\norm{\tilde u}_X\le R$. Since
$\cB u=b(v)$ on $E$ and $\cB u=b(0)=\cB\tilde u$ outside $E$, we have
\[
 \dual{\cB u-\cB\tilde u}{u-\tilde u}=\abs E\,\dual{b(v)-b(w)}{v-w},\quad
 \sn(u-\tilde u)\le c_\sn\abs E^{1/p}\norm{v-w}_V=\tau:=\frac{c_\sn R\norm{v-w}_V}{\rho}.
\]
Therefore, \eqref{eq:XW-hyp} yields
$R^p\rho^{-p}\dual{b(v)-b(w)}{v-w}\ge-C(\tau)\ge-\theta(\tau)\tau$, which is \eqref{eq:AUC}. In the
second case the left-hand side contains the additional term
$\abs E\dual{A_0v-A_0w}{v-w}\le\abs E\,c_1(2\rho)^{p-2}\norm{v-w}_V^2$, and
$\norm{v-w}_V=\tau\rho/(c_\sn R)$.
\end{proof}

Inequality \eqref{eq:AUC} is a one-sided uniform continuity condition that is invariant under the
scaling $(v,w)\mapsto(\lambda v,\lambda w)$, $b\mapsto\lambda^{1-p}b(\lambda\,\cdot)$. Compactness
plays no role in Theorem~\ref{thm:obstruction}, and a principal part of $p$-Laplacian type with
$p\ge2$ cannot compensate for a violation of \eqref{eq:AUC}.

\begin{theorem}\label{thm:XW}
Let \eqref{eq:b-growth} hold, and suppose that there exists a bounded modulus $\eps$ such that for
$\mu(h,k)=1+\norm h_Y+\norm k_Y$
\begin{equation}\label{eq:UC}
 \dual{b(h)-b(k)}{h-k}\ \ge\ -\eps\Bigl(\frac{\norm{h-k}_Y}{\mu(h,k)}\Bigr)\,\mu(h,k)^{p-1}\norm{h-k}_Y
 \qquad\text{for all }h,k\in Y .
\end{equation}
Let $E$ be the least concave majorant of $\tau\mapsto\eps(\tau^{1/p})^{p'}$ and $M_R=3^{p-1}(T+2R^p)$.
Then
\begin{equation}\label{eq:XW}
 \dual{\cB u-\cB v}{u-v}\ \ge\ -C_R\bigl(\norm{u-v}_{L_p(S;Y)}\bigr),\qquad
 C_R(t)=t\,\Bigl(M_R\,E\bigl(t^p/M_R\bigr)\Bigr)^{1/p'},
\end{equation}
for all $u,v\in L_p(S;Y)$ such that $\norm u_{L_p(S;Y)},\norm v_{L_p(S;Y)}\le R$, and $C_R\in\cN$. If
\eqref{eq:K} holds, then $\norm{\cdot}_{L_p(S;Y)}$ is a $W$-admissible seminorm on $X$, and $\cB$ has
$(X;W)$-semibounded variation. If the left-hand side of \eqref{eq:UC} is replaced by
$-\norm{b(h)-b(k)}_{Y^*}\norm{h-k}_Y$, then, moreover,
$\abs{\dual{\cB u-\cB v}{w}}\le(M_RE(t^p/M_R))^{1/p'}\norm w_{L_p(S;Y)}$ with
$t=\norm{u-v}_{L_p(S;Y)}$.
\end{theorem}

\begin{proof}
Let $m(t)=\mu(u(t),v(t))$ and $\delta(t)=\norm{u(t)-v(t)}_Y$. Then
$M:=\int_Sm^p\,dt\le3^{p-1}(T+\norm u^p+\norm v^p)\le M_R$. By \eqref{eq:UC} and H\"older's
inequality,
\[
 \dual{\cB u-\cB v}{u-v}\ge-\int_S\eps(\delta/m)\,m^{p-1}\delta\,dt
 \ge-\Bigl(\int_S\eps(\delta/m)^{p'}m^p\,dt\Bigr)^{1/p'}\norm{u-v}_{L_p(S;Y)} .
\]
By Lemma~\ref{lem:moduli}(c), $E$ is continuous, concave, nondecreasing and $E(0)=0$. Jensen's
inequality for the probability measure $M^{-1}m^p\,dt$ yields
\[
 \int_S\eps(\delta/m)^{p'}m^p\,dt\le M\int_SE\bigl((\delta/m)^p\bigr)\frac{m^p\,dt}{M}
 \le M\,E\Bigl(\frac1M\int_S\delta^p\,dt\Bigr)\le M_R\,E\bigl(t^p/M_R\bigr),
\]
where $t=\norm{u-v}_{L_p(S;Y)}$ and we use that $M\mapsto ME(x/M)$ is nondecreasing. This proves
\eqref{eq:XW}; moreover, $C_R$ is continuous and $C_R(t)/t\to0$. The seminorm
$\norm{\cdot}_{L_p(S;Y)}$ is continuous on $X$, because $V\subset Y$, and compact on $W$ by
\eqref{eq:K}. The last statement is proved in the same way.
\end{proof}

\begin{corollary}[subcritical growth]\label{cor:subcritical}
Let $b\colon Y\to Y^*$ be uniformly continuous on bounded sets and
$\norm{b(y)}_{Y^*}\le c(1+\norm y_Y^{q})$ for some $q\in[0,p-1)$. Then the two-sided version of
\eqref{eq:UC} holds; consequently, under \eqref{eq:K}, $\cB$ has two-sided $(X;W)$-semibounded
variation with respect to $\norm{\cdot}_{L_p(S;Y)}$.
\end{corollary}

\begin{proof}
Let $\eps(\tau)=\sup\{\norm{b(h)-b(k)}_{Y^*}\mu(h,k)^{1-p}:\norm{h-k}_Y\le\tau\mu(h,k)\}$. Then $\eps$
is nondecreasing, $\eps(0)=0$ and $\eps\le4c$. Let $M\ge1$. For pairs such that $\mu(h,k)\ge M$ the
quotient is at most $4cM^{q-p+1}$; for pairs such that $\mu(h,k)<M$ it is at most
$\varpi_M(\tau M)$, where $\varpi_M$ is the modulus of continuity of $b$ on the ball of radius $M$.
Hence $\limsup_{\tau\to0+}\eps(\tau)\le4cM^{q-p+1}$ for each $M$, so that $\eps$ is a modulus.
\end{proof}

\subsection{Superposition operators}\label{ss:superposition}
For scalar superposition operators the necessary condition \eqref{eq:AUC} and the sufficient
condition \eqref{eq:UC} coincide.

Let $\Omega\subset\R^N$ be a bounded open set, $p\ge2$, $V=W_0^{1,p}(\Omega)$, $H=L_2(\Omega)$,
$Y=L_p(\Omega)$ and $Q=S\times\Omega$; then \eqref{eq:K} holds. Let $\Phi\colon\R\to\R$ be continuous,
$\abs{\Phi(s)}\le c(1+\abs s^{p-1})$, and $b(y)=\Phi\circ y$, so that
$(\cB y)(t,x)=\Phi(y(t,x))$. For $\tau\ge0$ we set
\begin{equation}\label{eq:epsPhi}
 \eps_\Phi(\tau)=\sup\Bigl\{\frac{\bigl[(\Phi(a')-\Phi(a))\sgn(a-a')\bigr]^+}{(1+\abs a+\abs{a'})^{p-1}}:\
 a,a'\in\R,\ \abs{a-a'}\le\tau\,(1+\abs a+\abs{a'})\Bigr\}.
\end{equation}

\begin{corollary}\label{cor:scalar}
The following statements are equivalent.
\begin{enumerate}[label=\textup{(\roman*)}]
\item There exist $R>0$, a continuous seminorm $\sn$ on $X=L_p(S;W_0^{1,p}(\Omega))$ and a
nondecreasing function $C$, $C(t)=o(t)$ as $t\to0+$, such that \eqref{eq:XW-hyp} holds.
\item $\eps_\Phi(\tau)\to0$ as $\tau\to0+$.
\item $\cB$ has $(X;W)$-semibounded variation with respect to the seminorm $\norm{\cdot}_{L_p(Q)}$;
more precisely, \eqref{eq:XW} holds on the balls of $L_p(Q)$ with $\eps=\eps_\Phi$ and
$M_R=3^{p-1}(\abs Q+2R^p)$.
\end{enumerate}
By the second part of Theorem~\ref{thm:obstruction}, statement \textup{(i)} can equivalently be
required for $-\Delta_p+\cB$ instead of $\cB$.
\end{corollary}

\begin{proof}
(ii)$\Rightarrow$(iii). By the definition of $\eps_\Phi$,
$(\Phi(a)-\Phi(a'))(a-a')\ge-\eps_\Phi(\abs{a-a'}/\mu)\,\mu^{p-1}\abs{a-a'}$, where
$\mu=1+\abs a+\abs{a'}$, and $\eps_\Phi\le4c$. Substituting $a=u(t,x)$, $a'=v(t,x)$ and integrating
over $Q$, we repeat the proof of Theorem~\ref{thm:XW} with $S$ replaced by $Q$ and $Y$ by $\R$;
(iii)$\Rightarrow$(i) is trivial.

(i)$\Rightarrow$(ii). By contradiction suppose that $\eps_\Phi(\tau)\not\to0$. Then there exist
$\eta>0$ and $a_n\ne a_n'$ such that for $\mu_n=1+\abs{a_n}+\abs{a_n'}$
\[
 \tau_n=\abs{a_n-a_n'}/\mu_n\to0,\qquad(\Phi(a_n)-\Phi(a_n'))(a_n-a_n')\le-\eta\,\mu_n^{p-1}\abs{a_n-a_n'} .
\]
Since $\Phi$ is uniformly continuous on compact sets, $\mu_n\to+\infty$. Let us choose
$\chi\in C_c^\infty(\Omega)$, $0\le\chi\le1$, such that the measures $\vartheta_1$ of $\{\chi=1\}$ and
$\vartheta_2$ of $\{0<\chi<1\}$ satisfy $\vartheta_1>0$ and $8c\,\vartheta_2\le\eta\,\vartheta_1$, and
set $v_n=a_n\chi$, $w_n=a_n'\chi$. On $\{0<\chi<1\}$ we use
$\abs{\Phi(a_n\chi)-\Phi(a_n'\chi)}\le4c\mu_n^{p-1}$ and obtain
\[
 \int_\Omega\bigl(\Phi(v_n)-\Phi(w_n)\bigr)(v_n-w_n)\,dx
 \le(-\eta\vartheta_1+4c\vartheta_2)\,\mu_n^{p-1}\abs{a_n-a_n'}\le-\tfrac12\eta\vartheta_1\,\mu_n^{p-1}\abs{a_n-a_n'} .
\]
On the other hand, $\rho_n=\max\{\abs{a_n},\abs{a_n'}\}\norm\chi_V\to+\infty$,
$\norm{v_n-w_n}_V/\rho_n\le3\tau_n$ for sufficiently large $n$, and
$\rho_n^{p-1}\norm{v_n-w_n}_V\le\norm\chi_V^p\,\mu_n^{p-1}\abs{a_n-a_n'}$. Thus \eqref{eq:AUC} yields
$\frac12\eta\vartheta_1\le c_\sn R^{1-p}\norm\chi_V^p\,\theta(3c_\sn R\tau_n)\to0$, a contradiction.
For $-\Delta_p+\cB$ the proof is the same.
\end{proof}

\begin{example}\label{ex:scalar}
(a) Statement \textup{(ii)} holds if $\Phi=\Phi_1+\Phi_2$, where $\Phi_1$ is nondecreasing and either
$\Phi_2$ is uniformly continuous on $\R$, or $\Phi_2\in C^1(\R)$ and
$\Phi_2'(s)\ge-L(1+\abs s)^{p-2}$; in the latter case $\eps_\Phi(\tau)\le L\tau$. For $p=2$ this is the
one-sided Lipschitz condition. By the argument of Corollary~\ref{cor:subcritical}, \textup{(ii)} also
holds whenever $\abs{\Phi(s)}\le c(1+\abs s^q)$ with $q<p-1$.

(b) Let $p=2$ and $\Phi(s)=s\sin s$. Then $\Phi$ is smooth, $\abs{\Phi(s)}\le\abs s$, and for
$a_n=(2n+1)\pi$, $a_n'=a_n-\frac\pi2$ we have $\Phi(a_n)=0$ and $\Phi(a_n')=a_n-\frac\pi2$; hence
$\eps_\Phi(\tau)\ge\frac12$ for each $\tau>0$. By Corollary~\ref{cor:scalar}, neither
$\cB\colon y\mapsto y\sin y$ nor the operator $-\Delta+\cB$ of the equation
$y_t-\Delta y+y\sin y=f$ satisfies \eqref{eq:XW-hyp} on $X=L_2(S;H_0^1(\Omega))$ for any continuous
seminorm and any radius; in particular, they do not have $(X;W)$-semibounded variation. By
Theorem~\ref{thm:WW}, on the other hand, $\cB$ has two-sided $(W;W)$-semibounded variation, and
$-\Delta+\cB$ has $(W;W)$-semibounded variation.
\end{example}

\begin{remark}\label{rem:XWvsWW}
Both variants occur in the literature on evolution inclusions: $(X;W)$-semibounded variation is
assumed in \cite{KasyanovMelnik2008}, and $(W;W)$-semibounded variation in the Dubinskii-type
theorems of \cite{Kasyanov2010thesis}. For the critical growth $p-1$ the two notions are essentially
different: on $W$ continuity and growth of $b$ suffice, whereas on $X$ a condition of the type
\eqref{eq:UC} cannot be avoided. Thus Theorem~\ref{thm:old} and Corollary~\ref{cor:intrinsic} apply
to evolution problems with $X$ replaced by $W$, and not with the pair $(X,L_p(S;H))$ in the role of
$(X,Z)$.
\end{remark}

\section{Applications}\label{sec:applications}

We return to problem \eqref{eq:mp} and answer questions \textup{(Q1)}--\textup{(Q3)}. Semibounded variation
alone yields neither existence nor uniqueness; each result indicates the additional structure used.

\subsection{The stationary nonlocal problem}\label{ss:stationary}
Under continuity and growth assumptions only, the operator of problem \eqref{eq:mp} has semibounded
variation with respect to the norm of $L_2(\Omega)$.

Let $\Omega\subset\R^N$ be a bounded open set, $1<p<+\infty$, $p>2N/(N+2)$, and
$X=W_0^{1,p}(\Omega)$ with the norm $\norm u=\norm{\nabla u}_{L_p}$. Then $X$ is compactly embedded
in $L_2(\Omega)$; by $\norm{\cdot}_2$ we denote the norm of $L_2(\Omega)$ and by $c_\Omega$ the
embedding constant, $\norm u_2\le c_\Omega\norm u$. Let the following assumptions hold:
\begin{enumerate}[label=\textup{(A)},leftmargin=*]
\item $a\colon\Omega\times\R^N\to\R^N$ is a Carath\'eodory function,
$\abs{a(x,\xi)}\le k_0(x)+c_1\abs\xi^{p-1}$ with $k_0\in L_{p'}(\Omega)$, and there exists $c_0>0$
such that for all $\xi\ne\xi'$ and a.e.\ $x\in\Omega$
\[
 \bigl(a(x,\xi)-a(x,\xi')\bigr)\cdot(\xi-\xi')\ge
 \begin{cases}c_0\abs{\xi-\xi'}^p,&p\ge2,\\ c_0\abs{\xi-\xi'}^2(\abs\xi+\abs{\xi'})^{p-2},&1<p<2 ;\end{cases}
\]
\end{enumerate}
\begin{enumerate}[label=\textup{(G\arabic*)},leftmargin=*]
\item $\kappa\in L_2(\Omega)$, $m\colon\R\to\R$ is continuous, and $g\colon\Omega\times\R\to\R$ is a
Carath\'eodory function such that $\abs{g(x,s)}\le b_0(x)+c_g\abs s$, $b_0\in L_2(\Omega)$;
\item $\abs m\le m_\infty$, $\abs{m(r)-m(r')}\le\varpi_m(\abs{r-r'})$ and
$\abs{g(x,s)-g(x,s')}\le\varpi_g(\abs{s-s'})$ with concave moduli $\varpi_m$, $\varpi_g$, and
$g(\cdot,0)\in L_2(\Omega)$;
\item $\abs m\le m_\infty$ and $\abs{g(x,s)}\le b_0(x)+c_g\abs s^\sigma$ with $b_0\in L_2(\Omega)$ and
some $\sigma\in[0,1]$, $\sigma<p-1$.
\end{enumerate}
Assumption (A) holds for $a(x,\xi)=\abs\xi^{p-2}\xi$ with $c_0=2^{2-p}$ for $p\ge2$
\cite{Lindqvist2019} and with $c_0=p-1$ for $p<2$; the latter follows from
$D_\xi(\abs\xi^{p-2}\xi)\ge(p-1)\abs\xi^{p-2}I$ by integration along the segment from $\xi'$ to $\xi$.
The functions in \eqref{eq:wild} satisfy \textup{(G1)--(G3)} with $\sigma=0$. Let us define
$A=A_0+A_1\colon X\to X^*$ by
\[
 \dual{A_0u}{w}=\int_\Omega a(x,\nabla u)\cdot\nabla w\,dx,\qquad
 \dual{A_1u}{w}=m(\ell(u))\int_\Omega g(x,u)\,w\,dx,\qquad\ell(u)=\int_\Omega\kappa u\,dx .
\]

\begin{proposition}\label{prop:app-sbv}
Let assumptions \textup{(A)} and \textup{(G1)} hold, and let $s=\max\{p,2\}$, $m_R=c_0$ for $p\ge2$
and $m_R=c_0(2R)^{p-2}$ for $p<2$.
\begin{enumerate}[label=\textup{(\alph*)}]
\item $A$ is bounded, continuous and pseudomonotone. There exist moduli $\omega_R$ such that
\begin{align}
 \abs{\dual{A_1u-A_1v}{w}}&\le\omega_R\bigl(\norm{u-v}_2\bigr)\norm w_2,\label{eq:app-CM}\\
 \dual{Au-Av}{u-v}&\ge m_R\norm{u-v}^s-\omega_R\bigl(\norm{u-v}_2\bigr)\norm{u-v}_2\label{eq:app-garding}
\end{align}
for all $u,v\in B_R$ and $w\in X$. In particular, $A$ has semibounded variation with respect to the
compact seminorm $\norm{\cdot}_2$ and satisfies a G\aa rding inequality of order $s$.
\item Under assumption \textup{(G2)} one can take
\begin{equation}\label{eq:app-omega}
 \omega_R(t)=m_\infty\abs\Omega^{1/2}\varpi_g\bigl(t/\abs\Omega^{1/2}\bigr)+G_R\,\varpi_m\bigl(\norm\kappa_2t\bigr),
\end{equation}
where $G_R=\norm{g(\cdot,0)}_2+\abs\Omega^{1/2}\varpi_g\bigl(c_\Omega R/\abs\Omega^{1/2}\bigr)$.
\end{enumerate}
\end{proposition}

\begin{proof}
(a) By \textup{(A)} and the continuity of superposition operators \cite{AppellZabrejko1990}, $A_0$ is
bounded and continuous. For $p\ge2$ assumption \textup{(A)} gives
$\dual{A_0u-A_0v}{u-v}\ge c_0\norm{u-v}^p$. For $p<2$, $w=u-v$ and
$\Sigma=\abs{\nabla u}+\abs{\nabla v}$, H\"older's inequality with the exponents $\frac2p$ and
$\frac2{2-p}$ yields
\[
 \norm w^p=\int_\Omega\bigl(\abs{\nabla w}^2\Sigma^{p-2}\bigr)^{p/2}\Sigma^{(2-p)p/2}dx
 \le\Bigl(\int_\Omega\abs{\nabla w}^2\Sigma^{p-2}dx\Bigr)^{p/2}\norm\Sigma_{L_p}^{(2-p)p/2};
\]
hence $\dual{A_0u-A_0v}{w}\ge c_0\norm w^2\norm\Sigma_{L_p}^{p-2}\ge c_0(2R)^{p-2}\norm w^2$ on $B_R$.
Let $i\colon X\to Z=L_2(\Omega)$ be the embedding and $B(z)=m((\kappa,z)_{L_2})\,g(\cdot,z)$. By
\textup{(G1)}, $B\colon Z\to Z$ is continuous, and $A_1=i^*Bi$. Proposition~\ref{prop:natural} gives
\eqref{eq:app-CM} with $\omega_R(t)=\sup\{\norm{Bz-Bz'}_2:z,z'\in K_R,\ \norm{z-z'}_2\le t\}$, and
\eqref{eq:app-garding} follows. The pseudomonotonicity follows from Proposition~\ref{prop:minty}(c).

(b) As in Example~\ref{ex:diag}, the function $\tau\mapsto\varpi_g(\sqrt\tau)^2$ is concave, and
Jensen's inequality yields
$\norm{g(\cdot,z)-g(\cdot,z')}_2\le\abs\Omega^{1/2}\varpi_g(\norm{z-z'}_2/\abs\Omega^{1/2})$;
similarly, $\norm{g(\cdot,z')}_2\le G_R$ if $\norm{z'}_2\le c_\Omega R$. It remains to use the identity
$Bz-Bz'=m((\kappa,z))(g(\cdot,z)-g(\cdot,z'))+(m((\kappa,z))-m((\kappa,z')))g(\cdot,z')$.
\end{proof}

Thus the answer to \textup{(Q1)} is positive under the assumptions of Section~\ref{ss:motivation}
alone. For the functions in \eqref{eq:wild} we have $\varpi_m(t)=\min\{t^{1/2},1\}$, and the modulus
of continuity of $g$ is of order $1/\log(1/t)$ as $t\to0+$; hence $C_R(t)=t\,\omega_R(t)$ is $o(t)$
but not $O(t^{1+\delta})$ for any $\delta>0$.

\subsection{Variational inequalities: stability, compactness, determining modes}\label{ss:VI}
For variational inequalities with the operator $A$ we obtain a stability estimate, the norm
compactness of solution sets and a finite number of determining modes; coercivity is used only for
existence.

Let $K\subset X$ be a nonempty closed convex set. For $f\in X^*$ let $\mathcal S(f)$ be the set of
solutions of the variational inequality
\begin{equation}\label{eq:VI}
 u\in K,\qquad\dual{Au-f}{v-u}\ge0\quad\text{for all }v\in K .
\end{equation}
Let $(P_n)$ be orthogonal projections of finite rank in $L_2(\Omega)$ such that $P_nz\to z$ for each
$z$, and $\eps_n=\sup\{\norm{u-P_nu}_2:u\in B_1\}$. Since $I-P_n\to0$ uniformly on compact sets, we
have $\eps_n\to0$.

\begin{theorem}\label{thm:VI}
Let assumptions \textup{(A)} and \textup{(G1)} hold, and let $m_R$, $s$, $\omega_R$ be as in
Proposition~\ref{prop:app-sbv}.
\begin{enumerate}[label=\textup{(\alph*)}]
\item\textup{(Stability.)} If $u_j\in\mathcal S(f_j)\cap B_R$, $j=1,2$, then
\begin{equation}\label{eq:VI-stab}
 m_R\norm{u_1-u_2}^s\le\norm{f_1-f_2}_{X^*}\norm{u_1-u_2}+\omega_R\bigl(\norm{u_1-u_2}_2\bigr)\norm{u_1-u_2}_2 .
\end{equation}
\item\textup{(Compactness.)} If $f_n\to f$ in $X^*$ and $u_n\in\mathcal S(f_n)$ is a bounded
sequence, then a subsequence converges in $X$ to some $u\in\mathcal S(f)$. In
particular, $\mathcal S(f)\cap B_R$ is norm compact.
\item\textup{(Existence.)} Under assumption \textup{(G3)}, $A$ is coercive and
$\mathcal S(f)\ne\emptyset$ for each $f\in X^*$.
\item\textup{(Determining modes.)} If $u_1,u_2\in\mathcal S(f)\cap B_R$ and $P_nu_1=P_nu_2$, then
$\norm{u_1-u_2}\le(2R\eps_n\,\omega_R(2R\eps_n)/m_R)^{1/s}$. If $p\le2$, $\omega_R(t)\le L_Rt$ and
$L_R\eps_n^2<m_R$, then for $u_j\in\mathcal S(f_j)\cap B_R$
\begin{equation}\label{eq:VI-modes}
 \norm{u_1-u_2}\le K_1\norm{f_1-f_2}_{X^*}+K_2\norm{P_n(u_1-u_2)}_2,
\end{equation}
where $K_1=(m_R-L_R\eps_n^2)^{-1}$ and $K_2=2L_R\eps_nK_1+(L_RK_1)^{1/2}$; in particular, the
elements of $\mathcal S(f)\cap B_R$ are determined by their projections $P_nu$.
\end{enumerate}
\end{theorem}

\begin{proof}
(a) Substituting $v=u_2$ in the inequality for $u_1$ and $v=u_1$ in the inequality for $u_2$ and
adding, we obtain $\dual{Au_1-Au_2}{u_1-u_2}\le\dual{f_1-f_2}{u_1-u_2}$; it remains to use
\eqref{eq:app-garding}.

(b) Let $u_n\in B_R$. A subsequence converges in $L_2(\Omega)$, and by \eqref{eq:VI-stab} it is a
Cauchy sequence in $X$. Its limit $u$ belongs to $K\cap B_R$, and we pass to the limit in
\eqref{eq:VI}, because $A$ is continuous.

(c) By \textup{(A)} with $\xi'=0$, $\dual{A_0u}{u}\ge c_0\norm u^p-\norm{k_0}_{L_{p'}}\norm u$. By
\textup{(G3)} and H\"older's inequality,
$\norm{A_1u}_{X^*}\le m_\infty c_\Omega(\norm{b_0}_2+c_g\abs\Omega^{(1-\sigma)/2}c_\Omega^\sigma\norm u^\sigma)$.
Since $1+\sigma<p$ and $\norm{Au}_{X^*}\le c(1+\norm u^{p-1})$, we have
$\dual{Au}{u-v_0}/\norm u\to+\infty$ as $\norm u\to+\infty$ for each fixed $v_0\in K$. Since $A$ is
bounded and pseudomonotone and $X$ is reflexive, a solution exists by the theorem of Brezis
\cite{Brezis1968}.

(d) For $w=u_1-u_2$ we have $\norm w_2\le\norm{P_nw}_2+\eps_n\norm w$. The first statement follows
from \eqref{eq:VI-stab} with $f_1=f_2$, and \eqref{eq:VI-modes} is obtained as in the proof of
Theorem~\ref{thm:PT}(iv) with $G=\norm{P_nw}_2$.
\end{proof}

\begin{example}[the number of modes is sharp]\label{ex:modes}
Let $\Omega$ be connected, $p=2$, $a(x,\xi)=\xi$, $K=X=H_0^1(\Omega)$, $m\equiv1$ and
$g(x,s)=-\lambda_1\max\{-1,\min\{s,1\}\}$, where $0<\lambda_1<\lambda_2\le\dots$ are the Dirichlet
eigenvalues of $-\Delta$ and $\varphi_1\in L_\infty(\Omega)$ is a first eigenfunction. Then
\textup{(G1)--(G3)} hold with $\sigma=0$, $m_R=1$ and $\omega_R(t)=\lambda_1t$. If $P_n$ is the
projection onto the span of the first $n$ eigenfunctions, then $\eps_n^2=1/\lambda_{n+1}$, and
Theorem~\ref{thm:VI}(d) applies if $\lambda_{n+1}>\lambda_1$, that is, for $n=1$: \emph{one} mode
determines the solutions. This cannot be improved, because
$\mathcal S(0)\supset\{t\varphi_1:\abs t\,\norm{\varphi_1}_{L_\infty}\le1\}$. In general, for $p=2$
and $a(x,\xi)=\xi$ the number of determining modes in $B_R$ is at most the number of eigenvalues
$\lambda_k\le L_R$; under \textup{(G2)} with $\varpi_g(t)=L_gt$ and $\varpi_m(t)=L_mt$, formula
\eqref{eq:app-omega} gives $L_R=m_\infty L_g+L_m\norm\kappa_2(\norm{g(\cdot,0)}_2+L_gc_\Omega R)$.
\end{example}

Statements \textup{(a)}, \textup{(b)} and \textup{(d)} use neither coercivity nor any property of
$A_1$ except \eqref{eq:app-CM}; this answers \textup{(Q2)}. They do not follow from
pseudomonotonicity alone.

\subsection{A noncoercive problem}\label{ss:noncoercive}
The next problem is solvable for each right-hand side, although its operator is neither coercive nor
monotone: existence rests on the invertibility of the linear part and on the compactness provided by
the compact modulus of continuity.

Let $p=2$, $X=H_0^1(\Omega)$, and consider the problem
\begin{equation}\label{eq:noncoercive}
 -\Delta u+\mu\Bigl(\int_\Omega\kappa_1u\,dx\Bigr)\kappa_2+m\Bigl(\int_\Omega\kappa u\,dx\Bigr)g(x,u)=f
 \quad\text{in }\Omega,\qquad u=0\quad\text{on }\partial\Omega,
\end{equation}
where $\mu\ge0$, $\kappa_1,\kappa_2\in L_2(\Omega)$, $\kappa_1,\kappa_2\ge0$ a.e.\ in $\Omega$, and
$m$, $g$, $\kappa$ satisfy \textup{(G1)} and \textup{(G3)} with $\sigma<1$. Let
$\ell_j(u)=\int_\Omega\kappa_ju\,dx$, $L=-\Delta\colon X\to X^*$,
$\mathfrak Lu=Lu+\mu\,\ell_1(u)\kappa_2$ and $A=\mathfrak L+A_1$. By $\norm{\cdot}_{-1}$ we denote the
norm of $X^*=H^{-1}(\Omega)$, so that $\norm{\kappa_j}_{-1}\le c_\Omega\norm{\kappa_j}_2$.

\begin{theorem}\label{thm:noncoercive}
The following statements hold.
\begin{enumerate}[label=\textup{(\alph*)}]
\item\textup{(Noncoercivity.)} Let $\kappa_1$ and $\kappa_2$ be linearly independent and
$\mu>\mu_*:=\inf\{\norm u^2:\ell_1(u)=1,\ \ell_2(u)=-1\}$. Then there exists $u_0\in X$ such that
$\dual{A(tu_0)}{tu_0}\to-\infty$ as $t\to+\infty$. In particular, $A$ is neither coercive nor
monotone.
\item\textup{(Existence and a priori bound.)} For each $f\in X^*$ problem \eqref{eq:noncoercive} has
a weak solution, and each solution satisfies $\norm u\le R_*$, where $R_*$ is the largest root of the
equation $r=\alpha+\beta r^\sigma$ with
\[
 \alpha=\Gamma\bigl(\norm f_{-1}+m_\infty c_\Omega\norm{b_0}_2\bigr),\qquad
 \beta=\Gamma m_\infty c_gc_\Omega^{1+\sigma}\abs\Omega^{(1-\sigma)/2},\qquad
 \Gamma=1+\mu\norm{\kappa_1}_{-1}\norm{\kappa_2}_{-1} .
\]
Moreover, $R_*\le2\alpha+(2\beta)^{1/(1-\sigma)}$.
\item\textup{(Structure of the solution set.)} For all $u,v\in B_R$,
\[
 \dual{Au-Av}{u-v}\ge\norm{u-v}^2-\bigl(\mu\norm{\kappa_1}_2\norm{\kappa_2}_2\norm{u-v}_2+\omega_R(\norm{u-v}_2)\bigr)\norm{u-v}_2 ,
\]
where $\omega_R$ is as in Proposition~\ref{prop:app-sbv}. Consequently, the solution set of
\eqref{eq:noncoercive} is a nonempty norm compact subset of $B_{R_*}$, the stability estimate
\eqref{eq:PT} holds, and if $\omega_{R_*}(t)\le L_{R_*}t$, then the solutions are determined by their
first $n$ Fourier coefficients with respect to the Dirichlet eigenfunctions, where $n$ is the number
of eigenvalues $\lambda_k\le\mu\norm{\kappa_1}_2\norm{\kappa_2}_2+L_{R_*}$.
\end{enumerate}
\end{theorem}

\begin{proof}
(a) Since $H_0^1(\Omega)$ is dense in $L_2(\Omega)$, the functionals $\ell_1$, $\ell_2$ are linearly
independent on $X$, and there exists $u_0$ such that $\ell_1(u_0)=1$, $\ell_2(u_0)=-1$ and
$\norm{u_0}^2<\mu$. Then $\dual{\mathfrak L(tu_0)}{tu_0}=t^2(\norm{u_0}^2-\mu)$, while
$\abs{\dual{A_1(tu_0)}{tu_0}}\le c(t+t^{1+\sigma})$ by \textup{(G3)}.

(b) Let $z=L^{-1}\kappa_2$. Testing the equation $-\Delta z=\kappa_2\ge0$ with the negative part of
$z$, we see that $z\ge0$; hence $\vartheta:=\ell_1(L^{-1}\kappa_2)\ge0$. For $h\in X^*$ the equation
$\mathfrak Lu=h$ is equivalent to $u=L^{-1}h-\mu\,\ell_1(u)L^{-1}\kappa_2$; applying $\ell_1$, we find
$\ell_1(u)=\ell_1(L^{-1}h)/(1+\mu\vartheta)$. Thus $\mathfrak L$ is an isomorphism and, since $L$ is
an isometry,
\[
 \norm{\mathfrak L^{-1}h}\le\norm h_{-1}+\mu\,\frac{\norm{\kappa_1}_{-1}\norm h_{-1}}{1+\mu\vartheta}\norm{\kappa_2}_{-1}
 \le\Gamma\norm h_{-1}.
\]
The problem is equivalent to the fixed point equation $u=\mathcal T(u):=\mathfrak L^{-1}(f-A_1u)$. By
Proposition~\ref{prop:app-sbv} and Theorem~\ref{thm:main}, $A_1$ is continuous and maps bounded sets
into relatively compact sets; hence $\mathcal T$ is continuous and compact. As in the proof of
Theorem~\ref{thm:VI}(c), $\norm{\mathcal T(u)}\le\alpha+\beta\norm u^\sigma$. The function
$\psi(r)=r-\beta r^\sigma-\alpha$ is convex on $[0,+\infty)$, $\psi(0)\le0$ and $\psi(r)\to+\infty$
as $r\to+\infty$; thus $\psi\le0$ exactly on $[0,R_*]$. Therefore, $\mathcal T$ maps $B_{R_*}$
into itself, and Schauder's theorem provides a fixed point. Each solution satisfies
$\psi(\norm u)\le0$, i.e., $\norm u\le R_*$. Finally, $\psi(r)\ge0$ for
$r=2\alpha+(2\beta)^{1/(1-\sigma)}$, because then $\alpha\le r/2$ and $\beta r^\sigma\le r/2$.

(c) The inequality follows from \eqref{eq:app-CM} and
$\abs{\ell_1(u-v)\ell_2(u-v)}\le\norm{\kappa_1}_2\norm{\kappa_2}_2\norm{u-v}_2^2$. The remaining
statements follow from Theorem~\ref{thm:PT} and, for the last one, from the argument of
Theorem~\ref{thm:VI}(d) with $m_R=1$ and $\eps_n^2=1/\lambda_{n+1}$.
\end{proof}

The invertibility of $\mathfrak L$ follows from the sign condition $\kappa_1,\kappa_2\ge0$ and not from
coercivity: for sign-changing kernels the number $1+\mu\vartheta$ may vanish.

\subsection{Evolution problems}\label{ss:evolution}
We apply the results of Section~\ref{sec:bochner} to the parabolic counterpart of \eqref{eq:mp}, which
answers \textup{(Q3)}, and show that semibounded variation does not imply uniqueness.

Let $p\ge2$, $V=W_0^{1,p}(\Omega)$, $H=L_2(\Omega)$, $S=(0,T)$, let $X$ and $W$ be as in
Section~\ref{sec:bochner}, and consider the equation $u_t-\dv a(x,\nabla u)+m(\ell(u))\,g(x,u)=f$
under assumptions \textup{(A)}, \textup{(G1)} and $\abs m\le m_\infty$. The operator
$b(h)=m((\kappa,h))g(\cdot,h)$ is continuous on $H$ and has linear growth. By Theorem~\ref{thm:WW}
with $Y=H$, the induced operator $\cB$ has two-sided $(W;W)$-semibounded variation with respect to
$\norm{\cdot}_{L_p(S;L_2(\Omega))}$, and therefore the full operator has $(W;W)$-semibounded variation;
this is the hypothesis of the Dubinskii-type solvability theorems for evolution inclusions in
\cite{Kasyanov2010thesis}. If $p>2$ and \textup{(G2)} holds, then $b$ is uniformly continuous on
bounded sets by the proof of Proposition~\ref{prop:app-sbv}(b), and Corollary~\ref{cor:subcritical}
gives two-sided $(X;W)$-semibounded variation. For $p=2$ this fails in general
(Example~\ref{ex:scalar}).

Let now $\Omega$ be connected, $V=H_0^1(\Omega)$, $p=2$, $\kappa\in L_2(\Omega)\setminus\{0\}$, let
$a\colon\R\to[a_0,a_1]$ be continuous, $a_0>0$, and consider the problem
\begin{equation}\label{eq:nonlocal-par}
 u\in W,\qquad u'-a\bigl(\ell(u)\bigr)\Delta u=f\quad\text{in }X^*,\qquad u(0)=u_0 .
\end{equation}

\begin{theorem}\label{thm:evolution}
The following statements hold.
\begin{enumerate}[label=\textup{(\alph*)}]
\item Let $\abs{a(r)-a(r')}\le\varpi(\abs{r-r'})$ with a continuous modulus $\varpi$ that is positive
on $(0,+\infty)$ and satisfies the Osgood-type condition $\int_0^1s\,\varpi(s)^{-2}\,ds=+\infty$. Then
problem \eqref{eq:nonlocal-par} has at most one solution for all $f\in X^*$, $u_0\in H$. This holds
for Lipschitz continuous $a$.
\item Let $a=a_\alpha$ be as in Theorem~\ref{thm:nonlocal}(d) with $\alpha\in(0,1)$, let $\varphi_1$
be a first Dirichlet eigenfunction of $-\Delta$ with the eigenvalue $\lambda_1$, and let
$\ell(\varphi_1)=1$. Then for $f=\lambda_1\varphi_1$ and $u_0=\varphi_1$ problem
\eqref{eq:nonlocal-par} has infinitely many solutions.
\item If $\abs{a(r)-a(r')}\le\varpi(\abs{r-r'})$ with a continuous modulus $\varpi$ such that
$\varpi(t)=o(t^{1/2})$ as $t\to0+$, then the operator induced by $A_a$ has $(W;W)$-semibounded
variation: for all $u,v\in W$ such that $\norm u_W,\norm v_W\le R$,
\[
 \int_S\dual{A_au(t)-A_av(t)}{u(t)-v(t)}\,dt\ge-\frac{R^2}{4a_0}\,\varpi\bigl(\sn(u-v)\bigr)^2,\qquad
 \sn(w)=\max_{t\in[0,T]}\abs{\ell(w(t))},
\]
and $\sn$ is a compact seminorm on $W$.
\end{enumerate}
Consequently, for $\frac12<\alpha<1$ the operator $A_{a_\alpha}$ is bounded, continuous, coercive, of
class $(S)_+$, and has semibounded variation both on $V$ and, in the $(W;W)$ sense, on $X$; but the
Cauchy problem is not uniquely solvable. For $\alpha\le\frac12$ it does not have semibounded
variation.
\end{theorem}

\begin{proof}
(a) Let $u$, $v$ be solutions and $w=u-v$. The function $y(t)=\norm{w(t)}_H^2$ is absolutely
continuous, $y(0)=0$ and $y'=-2\dual{A_au-A_av}{w}$ a.e.\ on $S$. By \eqref{eq:Aa-id}, for a.e.\
$t\in S$,
\[
 \dual{A_au-A_av}{w}\ge a_0\norm w_V^2-\varpi(\abs{\ell(w)})\norm v_V\norm w_V\ge-\frac{\norm{v(t)}_V^2}{4a_0}\,\varpi\bigl(\norm\kappa_2\,y(t)^{1/2}\bigr)^2 .
\]
Hence $y'\le\gamma(t)\,G(y)$, where $\gamma=\norm{v(\cdot)}_V^2/(2a_0)\in L_1(S)$ and
$G(r)=\varpi(\norm\kappa_2r^{1/2})^2$, and $\int_0^1dr/G(r)=+\infty$ by the substitution
$s=\norm\kappa_2r^{1/2}$. Suppose that $y(t_1)>0$ and let $t_0=\max\{t<t_1:y(t)=0\}$. For
$t\in(t_0,t_1)$,
\[
 \int_{y(t)}^{y(t_1)}\frac{dr}{G(r)}=\int_t^{t_1}\frac{y'(\tau)}{G(y(\tau))}\,d\tau\le\int_S\gamma\,d\tau<+\infty,
\]
whereas the left-hand side tends to $+\infty$ as $t\to t_0+$; cf.\ \cite{Bihari1956}. Thus $y\equiv0$.

(b) For $\theta\in C^1([0,T])$ the function $u(t)=\theta(t)\varphi_1$ belongs to $W$,
$\ell(u(t))=\theta(t)$ and $u'-a(\ell(u))\Delta u=(\theta'+\lambda_1a(\theta)\theta)\varphi_1$. Hence
$u$ is a solution of \eqref{eq:nonlocal-par} with the given data if and only if
$\theta'=\lambda_1(1-a(\theta)\theta)$, $\theta(0)=1$. One solution is $\theta\equiv1$. For
$\theta=1-\zeta$ with $0\le\zeta\le1$ the equation takes the form
\[
 \zeta'=\lambda_1h(\zeta),\qquad h(\zeta)=\zeta^\alpha-\zeta-\zeta^{1+\alpha},\qquad\zeta(0)=0 .
\]
Let us choose $\zeta_0\in(0,1)$ such that $h(\zeta)\ge\frac12\zeta^\alpha$ on $[0,\zeta_0]$. Since
$\alpha<1$, the function $\Theta(\zeta)=\int_0^\zeta dr/(\lambda_1h(r))$ is finite, continuous and
strictly increasing on $[0,\zeta_0]$; its inverse $\zeta\colon[0,\Theta(\zeta_0)]\to[0,\zeta_0]$ is
positive for $t>0$ and satisfies the differential equation, also at $t=0$, because
$\zeta/\Theta(\zeta)\le\lambda_1(1-\alpha)\zeta^\alpha\to0$. Since $h$ is locally Lipschitz on $(0,1]$
and $h(1)<0$, this solution extends to $[0,+\infty)$ with values in $(0,1)$ for $t>0$. For each
$\varsigma\ge0$ the function $\zeta_\varsigma(t)=\zeta((t-\varsigma)^+)$ is another $C^1$ solution,
and $u_\varsigma=(1-\zeta_\varsigma)\varphi_1$, $0\le\varsigma<T$, are pairwise different solutions of
\eqref{eq:nonlocal-par}.

(c) The estimate follows as in (a) from
$\int_S\varpi(\abs{\ell(w(t))})^2\norm{v(t)}_V^2dt\le\varpi(\sn(w))^2\norm v_X^2$. The set
$\{\ell(w(\cdot)):\norm w_W\le1\}$ is bounded in $C([0,T])$, because $W\subset C([0,T];H)$
continuously. For $\kappa\in V$ it is equicontinuous, since
$\abs{\ell(w(t))-\ell(w(s))}\le\norm\kappa_V\abs{t-s}^{1/2}\norm{w'}_{X^*}$; for $\kappa\in H$ it is a
uniform limit of such sets. By the Arzel\`a--Ascoli theorem, $\sn$ is compact on $W$. The last
statements summarize Theorem~\ref{thm:nonlocal} and \textup{(b)}, \textup{(c)} with
$\varpi(t)=t^\alpha$.
\end{proof}

The local monotonicity condition of \cite{LiuRockner2010} corresponds to the quadratic case
$C_R(t)=c_Rt^2$ with the norm of $H$, for which uniqueness follows from Gronwall's lemma; by
Theorem~\ref{thm:evolution}, between this case and the general case $C_R(t)=o(t)$ uniqueness may
fail. For nonlocal diffusion problems with merely continuous coefficients, solution sets without
uniqueness were studied in a multivalued framework; see, e.g.,
\cite{CaraballoHerreraCobosMarinRubio2017}.

\section{Open problems}\label{sec:open}

The results of Sections~\ref{sec:main}--\ref{sec:applications} leave open the following questions.
They concern the role of reflexivity, the structure of semibounded variation, and evolution problems.

\begin{problem}[non-reflexive spaces]\label{prob:nonreflexive}
Characterize the Banach spaces $X$ in which every weak-to-strong continuous operator
$A\colon X\to X^*$ has a compact modulus of continuity. Reflexive spaces have this property
(Theorem~\ref{thm:reflexive}), infinite-dimensional spaces with the Schur property do not
(cf.\ Example~\ref{ex:l1}), and for duals of separable spaces the weak$^*$ analogue holds
(Remark~\ref{rem:dual}). Is reflexivity necessary? What happens in $c_0$ or $L_1(0,1)$?
\end{problem}

\begin{problem}[global factorization]\label{prob:extension}
In Theorem~\ref{thm:main}(d) the map $B$ is defined and uniformly continuous on each compact set
$K_R$. Can $Z$, $i$ and $B$ be chosen so that $B$ is defined and continuous on the whole space $Z$?
Can $Z$ be chosen reflexive, or a Hilbert space if $X$ is a Hilbert space? By Example~\ref{ex:demi}, $B$
and the seminorm cannot be prescribed independently.
\end{problem}

\begin{problem}[structure of semibounded variation]\label{prob:structure}
By Proposition~\ref{prop:garding}(b), an operator with quadratic semibounded variation with respect to
a Hilbertian compact seminorm is, on each ball, the sum of a monotone operator and a compact linear
one. Is every radially continuous operator with semibounded variation on a reflexive space the sum,
on each ball, of a monotone operator and an operator with a compact modulus of continuity?
By Example~\ref{ex:sawtooth}, this fails without continuity, and by Theorem~\ref{thm:nonlocal} it
fails globally.
\end{problem}

\begin{problem}[the pair $(X;W)$]\label{prob:XW}
For superposition operators Corollary~\ref{cor:scalar} characterizes $(X;W)$-semibounded variation.
For a general continuous $b\colon Y\to Y^*$ there is a gap between the necessary condition
\eqref{eq:AUC}, which involves the norm of $V$ and large scales only, and the sufficient condition
\eqref{eq:UC}. Close this gap. Does the operator induced by the nonlocal diffusion $A_a$ from
Theorem~\ref{thm:evolution}(c) have $(X;W)$-semibounded variation for some nonconstant $a$?
\end{problem}

\begin{problem}[upper semicontinuous perturbations]\label{prob:usc}
Proposition~\ref{prop:multi} covers multivalued perturbations that are continuous in the Hausdorff
metric, and Example~\ref{ex:sharp}(b) shows that upper semicontinuity is not sufficient. Find a
counterpart of the compact modulus of continuity for upper semicontinuous maps with convex
weak$^*$ compact values, such as Clarke subdifferentials composed with compact operators, that
contains the relaxed monotonicity conditions of the theory of hemivariational inequalities
\cite{MigorskiOchalSofonea2013} as the quadratic case.
\end{problem}

\begin{problem}[uniqueness thresholds and stochastic equations]\label{prob:stoch}
Theorem~\ref{thm:evolution} suggests that for evolution equations $u'+A(u)=f$ with
$\dual{Au-Av}{u-v}\ge-C_R(\norm{u-v}_H)$ the natural uniqueness condition is of Osgood type,
$\int_0\!r\,dr/C_R(r)=+\infty$, whereas existence should require only $C_R(t)=o(t)$ with respect to a
compact seminorm. Prove or disprove such an existence theorem in the variational framework of
\cite{LiuRockner2010,RocknerShangZhang2024} for stochastic equations, where the quadratic case is the
local monotonicity condition, and determine whether the solutions can be selected in a measurable or
Markovian way when uniqueness fails.
\end{problem}

\bibliographystyle{amsplain}
\bibliography{references}

\end{document}